\pdfoutput=1

\documentclass[11pt,a4paper]{article}
\usepackage[margin=26mm,top=24mm,bottom=25mm,headheight=14pt]{geometry}
\usepackage{amsmath,amssymb}
\input{glyphtounicode}
\usepackage{xcolor}
\definecolor{navy}{RGB}{21,65,104}
\usepackage{mathrsfs,tikz}
\usepackage[colorlinks=true,linkcolor=navy,citecolor=navy,urlcolor=navy,
bookmarksnumbered=true,pdftitle={A Geometric Characterization of Boundary Controllability for Hyperbolic Conservation Laws},
pdfauthor={Yuesheng Zhuo, Zhaobo Liu, Feizheng Huang},pdfsubject={Hugoniot chords, exact control and minimum time},
pdfkeywords={hyperbolic conservation laws, exact boundary controllability, entropy solutions, BV solutions, Hugoniot chords, minimum control time, rarefaction curvature, Lean 4}]{hyperref}
\usepackage{microtype}
\usepackage{needspace}
\allowdisplaybreaks[2]
\numberwithin{equation}{section}
\DeclareMathOperator{\TV}{TV}
\DeclareFontFamily{U}{rsfs}{\skewchar\font127}
\DeclareFontShape{U}{rsfs}{m}{n}{<-6>rsfs5 <6-9>rsfs7 <9->rsfs10}{}
\begin{document}
\begin{center}
{\LARGE\bfseries A Geometric Characterization of Boundary\\[4pt]Controllability for Hyperbolic Conservation Laws\par}
\medskip
{\large Yuesheng Zhuo,\quad Zhaobo Liu\textsuperscript{*},\quad and Feizheng Huang\par}
\smallskip
{\small Institute for Advanced Study, Shenzhen University, Shenzhen, China\par}
\end{center}
\begingroup
\renewcommand{\thefootnote}{\fnsymbol{footnote}}
\footnotetext[1]{Corresponding author. Emails:
\href{mailto:yorzenn@gmail.com}{\texttt{yorzenn@gmail.com}} (Y.~Zhuo),
\href{mailto:liuzhaobo@szu.edu.cn}{\texttt{liuzhaobo@szu.edu.cn}} (Z.~Liu),\\
and \href{mailto:1755064921@qq.com}{\texttt{1755064921@qq.com}} (F.~Huang).}
\endgroup
\begin{abstract}
We characterize exact boundary control to constants for small BV entropy solutions of strictly hyperbolic conservation laws on an interval. For two genuinely nonlinear fields with speeds of opposite signs, orient rarefaction curves by increasing speed and the plane by their tangents, negative speed first. Local control to prescribed or free constants holds if and only if every neighborhood of the base state contains a straight or negatively curved rarefaction arc. For any number of genuinely nonlinear or linearly degenerate fields, even with zero speeds, limits of polygons built from Hugoniot chords determine controllability and the minimum time. Smooth fluxes can agree to all orders at the base state yet differ in controllability, and on some smooth families no finite adaptive procedure using point and local wave queries decides controllability. We also characterize attainable interior jumps and show that, for nonzero speeds, local exact transfer between small BV profiles holds if and only if all fields are linearly degenerate.
\end{abstract}
\begin{quote}\small
\end{quote}
\section{Introduction}

We study local exact boundary control to constant states for strictly hyperbolic systems
\begin{equation}\label{eq:1.1}
 U_t+F(U)_x=0,\qquad 0<x<L ,
\end{equation}
where $L>0$, $\Omega\subset\mathbb R^n$ is open and $F\in C^2(\Omega,\mathbb R^n)$. Near $p\in\Omega$, $DF$ has real eigenvalues $\lambda_1<\cdots<\lambda_n$, with no sign restriction. Choose right eigenvectors $r_i$ and dual rows $\ell_i$ so each $D\lambda_i r_i$ is positive (genuinely nonlinear, GN) or identically zero (linearly degenerate, LD). Set
\[
 \mathcal X_s=\{v\in\mathrm{BV}((0,L);\mathbb R^n):N_p(v)\le s\},\qquad N_q(v)=\|v-q\|_\infty+\TV v .
\]
A \emph{process of budget $\rho$} is a weak solution $U\in C([0,T],\mathcal X_\rho)$ of \eqref{eq:1.1} in the open strip, with the $L^1$ metric. The equation implies space-time BV by $D_tU=-D_xF(U)$ on the strip. At $\mathcal H^1$-a.e. jump $u_-\to u_+=\mathscr S_i(a,u_-)$ we impose Liu's condition \cite{liu,bd} in the notation of \eqref{eq:3.1}: $\sigma_i(\tau,u_-)\ge\sigma_i(a,u_-)$ for $\tau$ between $0$ and $a$, selecting Lax shocks and contacts. Controls act through endpoint traces, possibly distinct from Dirichlet data, without temporal variation bounds \cite{bc,g1}. Local exact control to prescribed constants ($\mathsf C$) requires for each small $\rho>0$ some $0<\delta\le\rho$, $0<T<\infty$ with
\[
 v\in\mathcal X_\delta,\quad |q-p|\le\delta
 \quad\Longrightarrow\quad
 U(0)=v,\quad U(T)=\boldsymbol q\ \text{ in }L^1\quad\text{for some process of budget }\rho ,
\]
where $\boldsymbol q$ denotes the constant profile. Restricting the initial data to constants defines $\mathsf K$. For $\mathsf C_0$, time and target may depend on the input, with $|q-p|\le\rho$. Write $T_\#(\rho,\delta)$ for the infimal common time in each class ($\#=C,0,K$), possibly infinite. In the free case the target may still vary.

Coron and Nguyen \cite{cn} study optimal times for one-sided boundary control of linear hyperbolic systems. Li and Yu treat one-sided null control with LD incoming fields \cite{ly1} and local BV transfer for noncharacteristic LD systems \cite[Thm.~1.3]{ly}. Scalar laws lack interactions between families \cite{am,horsin,leautaud}. In Temple systems shock and rarefaction curves coincide \cite{abc,ac}. Large shocks overcome the DiPerna obstruction \cite{gd} but exceed our budget. Glass proved local control to constants for isentropic \cite{g1} and non-isentropic \cite{g2} Euler flows and asked which systems admit it \cite[Open Problem~4, p.~203]{g3}. Bressan and Coclite \cite[Thm.~2]{bc} found planar GN systems with persistent dense shocks under all controls of small variation.

Theorem~2.1 answers Glass's question for two GN fields with speeds of opposite signs. A straight rarefaction arc permits scalar control. Negative curvature lets a shock sweep out all but rarefactions. If neither occurs arbitrarily near the base state, dense shocks obstruct control. In any dimension chord polygons determine control and minimum times even with LD fields or zero speeds (Theorems~2.2--2.3). Proposition~2.5 treats linear quotients. Rational approximations to flux values suffice, yet controllability is $\Pi^0_3$-complete on certain compact smooth families sharing an infinite jet (Theorem~2.6). Theorems~2.7--2.8 characterize terminal jumps and show that for nonzero speeds local exact BV transfer holds precisely when all fields are LD.

We use Euclidean norms, essential extrema, function norms on $(0,L)$ by default, closed balls $\overline B_s(q)$ with $\overline B_s=\overline B_s(0)$ and traces $v(x\pm)$. Uniform constants may vary unless fixed. Subscripts on $\lesssim,\gtrsim,\asymp$ mark dependence.

After the results in Section~2, Sections~3--7 prove the criteria, Sections~8--10 treat sharp times and examples, and Sections~11--12 prove Theorems~2.6--2.8.

\section{Main results}

Consider $n=2$ with two GN fields and speeds $\lambda_1(p)<0<\lambda_2(p)$. Orient rarefaction curves by increasing speed and the plane by $(r_1,r_2)$. Positive rescaling preserves the signs of
\[
 K_i=\frac{\det(r_i,Dr_i\,r_i)}{\det(r_1,r_2)},\qquad i=1,2.
\]
Let $\mathcal L_i$ be the union of relative interiors of nontrivial straight $r_i$-arcs.

\smallskip\noindent\textbf{Theorem 2.1.}
\textit{Here $\mathsf C$ and $\mathsf C_0$ hold at $p$ if and only if}
\begin{equation}\label{eq:1.2}
 p\in\overline{\{K_1<0\}\cup\{K_2<0\}\cup\mathcal L_1\cup\mathcal L_2}.
\end{equation}
\textit{When \eqref{eq:1.2} holds, for every $0<c<\min_i|\lambda_i(p)|$, every sufficiently small $\rho>0$, and every sufficiently small $\delta>0$, one has $T_C(\rho,\delta)\le 4L/c$.}

\subsection{Chord polygons and general characterization}

To decide controllability and compute exact minimum times in any dimension, we discretize $(0,L)$ into $N$ equal cells and test piecewise-constant chord profiles against $1$-Lipschitz functionals $A$. Each level $N$ produces a convex polygon whose lower boundary $\Gamma_N(\xi)$ measures the trade-off between time and transport error. In the limit, the local bottom-edge length $\ell^\#(b)$ decides local controllability, while the fixed-radius bottom-edge length $a^\#(b;\rho,\delta)$ determines the corresponding minimum time.

Fix constant rows $X_i$ with $X_ir_i(p)>0$ and rescale $r_i(u)$ locally so $X_ir_i(u)=1$, adjusting the dual rows accordingly. Local signed Hugoniot chords satisfy
\begin{equation}\label{eq:3.1}
 v=\mathscr S_i(a,u),\qquad X_i(v-u)=a,\qquad F(v)-F(u)=\sigma_i(a,u)(v-u),
\end{equation}
along the continuous branch with $\sigma_i(0,u)=\lambda_i(u)$. For every chord, including the trivial one, the height
\begin{equation}\label{eq:3.2}
 P_i(u,v)=|v-u|(\lambda_i(v)-\lambda_i(u))_+
\end{equation}
vanishes precisely for admissible orientations, where $\lambda_i(v)\le\lambda_i(u)$.

A word $w=(w_1,\dots,w_m)$ specifies constant states on the $m$ equal cells of $(0,L)$, with budget and $L^1$ distance
\begin{equation}\label{eq:3.3} R(w)=\max_j|w_j-p|+\sum_{j<m}|w_{j+1}-w_j|,\qquad
 d_m(u,v)=\frac Lm\sum_{j=1}^m|u_j-v_j|.
\end{equation}
Write $q^m=(q,\dots,q)$ for constant words and $\partial_j w$ for the face obtained by deleting letter $j$, an operation that cannot increase the budget. Given a small outer radius $b>0$ and level $N\ge1$, we set
\[
 h=b/(N+1)^5,\qquad Q_N^s=(p+h\mathbb Z^n)\cap\overline B_s(p).
\]
The exponent $5$ gives $N^3h/b=N^3/(N+1)^5=O(N^{-2})$, ensuring quantitative convergence in Section~11.1. Starting from $w_1\in Q_N^b$, we form chord words $w_{j+1}=\mathscr S_{i_j}(a_j,w_j)$ with $a_j\in h\mathbb Z$ and $R(w)\le b$. Only the first letter need lie on the grid. The labeled chord words of lengths $N$ and $N+1$ form $\mathscr U_N$ and $\mathscr W_N$, respectively.

Using unit basis vectors $e_u$ on unlabeled words and chord speeds $c_j=\sigma_{i_j}(a_j,w_j)$, define the discrete drift $H_w$ and total height $P(w)$ on each longer word $w\in\mathscr W_N$ by
\begin{equation}\label{eq:3.4}H_w=\frac NL\sum_{j=1}^N c_j(e_{\partial_{j+1}w}-e_{\partial_jw}),\qquad P(w)=\sum_{j=1}^NP_{i_j}(w_j,w_{j+1}).
\end{equation}
For $0<\delta\le\rho\le b$, the budget penalty on longer words is
\begin{equation}\label{eq:3.5}
 \mathscr L_m(s)=\{u\in(Q_N^s)^m:R(u)\le s\},\qquad
 D_N^\rho(w)=\min_{v\in\mathscr L_{N+1}(\rho)}d_{N+1}(w,v),
\end{equation}
except that $D_N^\rho=0$ in the local row of \eqref{eq:3.7}. On all $N$-letter inputs, targets and faces, ignoring labels and allowing non-chord words, we test with real functionals $A$ satisfying
\begin{equation}\label{eq:3.6}
 A(p^N)=0,\quad\operatorname{Lip}_{d_N}A\le1,\quad
 \beta_N(A)=\max_{w\in\mathscr W_N}(H_w\cdot A-P(w)-D_N^\rho(w)).
\end{equation}
Testing on $p^{N+1}$ shows that $\beta_N(A)\ge0$.

In the test triples $(u,Q,r)$ below, $\mathsf K$ requires constant $u$.
\begin{equation}\label{eq:3.7}
\begin{array}{c|cccc}
 &u& Q\ (\mathsf C,\mathsf K)&Q\ (\mathsf C_0)&r\\ \hline
 \text{local}&\mathscr U_N&\{q\},\ q\in Q_N^b&Q_N^b&\max\{R(u),\operatorname{dist}(p,Q)\}/b\\
 \text{fixed}&\mathscr L_N(\delta)&\{q\},\ q\in Q_N^\delta&Q_N^\rho&0
\end{array}
\end{equation}
Each class defines the closed convex polygon of points $(\xi,z)\in[0,1]\times[0,2Lb]$ satisfying
\begin{equation}\label{eq:3.8} z\ge\Gamma_N(\xi):=\max_{(u,Q,r),A}
 \{(\xi-r)_+(\min_{q\in Q}A(q^N)-A(u))-(1-\xi)\beta_N(A)\}.
\end{equation}
The linear program for \eqref{eq:3.8} and its dual are stated at the start of Section~3.

For $\#\in\{C,0,K\}$, write $\Gamma_N^\#,\Gamma^\#$ for the lower boundary and its limit. Denote $\max\{\xi:\Gamma^\#(\xi)=0\}$ by $\ell^\#(b)$ in local tests and $a^\#(b;\rho,\delta)$ at fixed radii. For individual data $X\in\mathcal X_\rho$ and nonempty compact $Q\subset\overline B_\rho(p)$, use a single triple at each level with the cell means of $X$, a finite $1/N$-net in $Q$ not necessarily on the grid, and $r=0$.

With the dual rows $\ell_i$ from Section~1, the directional norm $g_u$ and anisotropy factor $\kappa(u)$ in
\begin{equation}\label{eq:3.9}g_u(z)=\sum_i|r_i(u)|\,|\ell_i(u)z|,\qquad\kappa(u)=\max_{|z|=1}g_u(z)=\max_{\eta_i=\pm1}\Bigl|\sum_i\eta_i|r_i(u)|\ell_i(u)\Bigr|
\end{equation}
are independent of the choice of eigenvector normalization.

\smallskip\noindent\textbf{Theorem 2.2.}
\textit{For small $b>0$, all local and fixed-radius polygons converge in Hausdorff distance, with uniform convergence of their lower boundaries.}

\smallskip\noindent \textit{(a) Each property $\mathsf C,\mathsf C_0,\mathsf K$ holds if and only if}
\begin{equation}\label{eq:3.10}\ell^\#(b)>0\quad\text{for every sufficiently small }b>0,
\end{equation}
\textit{or for arbitrarily small radii. Locally, prescribed controllability holds if and only if both free control and control between constants hold.}

\smallskip\noindent \textit{(b) For $0<\delta\le\rho\le b$ with $b\ge\kappa(p)\rho$,}
\begin{equation}\label{eq:3.11}T_{\#}(\rho,\delta)=\frac{1-a^{\#}(b;\rho,\delta)}{a^{\#}(b;\rho,\delta)},
\end{equation}
\textit{with the convention $T_\#(\rho,\delta)=+\infty$ when $a^\#(b;\rho,\delta)=0$. For a fixed pair $(X,Q)$ the same formula uses its own limiting bottom length. All finite minima are attained.}

\smallskip\noindent \textit{(c) After normalizing $(L,b,p)$ to $(1,1,0)$, each local or fixed-radius test admits a rational approximation with the same limit using $O_n((N+1)^{5n/2})$ nearby flux values accurate to $(N+1)^{-5}$ at level $N$. The same holds for $(X,Q)$ given rounded cell means and target nets as in Section~11.1.}

\subsection{Variation bounds, planar recovery, and quotients}

For $X\in\mathcal X_\rho$, using the continuous representative outside its jump set $J_X$ and polar density $\dot X^d$ of the diffuse derivative $D^dX$, we set
\begin{equation}\label{eq:3.12}\mathcal{V}(X)=\|X-p\|_{\infty}+\int g_{X(x)}(\dot{X}^d(x))\,\mathrm d|D^dX|(x)+\sum_{x\in J_X}|X(x+)-X(x-)|.
\end{equation}

\smallskip\noindent\textbf{Theorem 2.3.}
\textit{For all $0<\delta\le\rho\le b$, the right-hand side of \eqref{eq:3.11} equals the infimal uniform time among processes of budget $\rho$ satisfying}
\begin{equation}\label{eq:3.13}\mathcal{V}(U(t))\le b\qquad\text{for almost every }t.
\end{equation}
\textit{Every finite minimum time is attained, and the same holds for each fixed pair $(X,Q)$.} Even transfers between constants can take longer under \eqref{eq:3.13} (see \eqref{eq:9.3}--\eqref{eq:9.4}).

\smallskip\noindent\textbf{Corollary 2.4.}
\textit{In the planar setting of Theorem~2.1, the tests \eqref{eq:3.10} for $\mathsf C,\mathsf C_0$ are each equivalent to \eqref{eq:1.2}. If \eqref{eq:1.2} fails, both local lengths vanish for all sufficiently small $b$, as does the free fixed-radius length for all $0<\delta\le\rho=b$.}

\smallskip\noindent\textbf{Proposition 2.5.}
\textit{If a linear surjection $P:\mathbb R^n\to\mathbb R^m$ with $0<m<n$ satisfies $PF=G\circ P$ locally, each of the three control properties passes to $(G,Pp)$. Conversely, each property lifts if all characteristic speeds on $\ker P$ at $p$ share one strict sign.}

\subsection{Flux complexity, terminal jumps, and exact BV transfer}

To test whether part of the system evolves independently, we call a local submersion $\pi$ with $D\pi\,DF=B(\pi)D\pi$ for some matrix field $B$ an \emph{autonomous quotient}, and a $C^1$ surface tangent to two fields a \emph{shock-invariant surface} for them if closed under their short shocks.

\smallskip\noindent\textbf{Theorem 2.6.}
\textit{(a) In the relative $C^1$ topology of fluxes satisfying the local hypotheses on a common domain, $\mathsf C,\mathsf C_0,\mathsf K$ are $\Pi^0_3$ sets. For any prescribed simple spectrum at $p$ containing both signs and no zero, $\mathsf C,\mathsf C_0$ are $\Pi^0_3$-complete even on a compact $C^\infty$ family of GN fluxes sharing an infinite jet at $p$.}

\textit{(b) No deterministic procedure using finitely many adaptive point and local wave queries decides $\mathsf C$ or $\mathsf C_0$ on these compact families, even with full jets.}

\textit{Moreover, these families may be chosen with all cross derivatives $D\lambda_i r_j$ ($i\ne j$) nonzero, no smooth autonomous quotient of intermediate rank, and in dimension three with $\ell_2[r_3,r_1]\ne0$ and no two-family shock-invariant surface through $p$.} See Section~11 for the admissible queries.

Multiple wave mergers can produce terminal jumps outside the Hugoniot locus (cf.~\cite{bl,byu}). Normalizing \eqref{eq:3.1} with $X_i=\ell_i(p)$, we form finite chains from $A$ in decreasing family order, where each family contributes a finite GN shock string, one signed LD contact, or no wave. Let $\mathcal B_r(A)$ be the closure of endpoints with total absolute strength at most $r$.

\smallskip\noindent \textbf{Theorem 2.7.} \textit{For some $C>0$, every interior jump $A\to D$ at positive time within a small budget $\eta$ satisfies $D\in\mathcal B_{C\eta}(A)$. Conversely, for $A$ near $p$, small $r\ge0$ and $D\in\mathcal B_r(A)$, one can realize traces $A,D$ at any prescribed interior point and positive time from some datum with $\sup_t N_A(U(t))\le Cr$. For jumps attained within small budgets, $r=C|D-A|$ suffices.}

\emph{Local exact transfer} means that for each small budget $\rho>0$ some $0<\delta\le\rho$ and $T>0$ allow every transfer between profiles in $\mathcal X_\delta$ at time $T$ within budget $\rho$.

\smallskip\noindent\textbf{Theorem 2.8.}
\textit{For $m=\min_i|\lambda_i(p)|>0$, local exact transfer holds if and only if all fields are LD. In this LD case, for some $C>0$, $0<r_*\le1$, all small $\rho>0$ and $0<\delta\le r_*\rho$, the infimal uniform time on $\mathcal X_\delta$ lies in $[L/m-CL\rho^2/\delta,L/m+CL\delta]$. Even if speeds vanish, small budgets exclude small interior jumps $A\to\mathscr S_i(a,A)$ at positive times for GN $i$ and $a>0$.}

\section{Time and error in the limiting polygon}

Set $\rho=b$ in local tests. Fix $M>\sup_{\overline B_{2b}(p)}\|DF\|$ and take data small enough that all line evolutions use speed bands in $(-M,M)$. Adjacent faces in \eqref{eq:3.4} differ in one letter, so
\begin{equation}\label{eq:4.1}
 |A(\partial_{j+1}w)-A(\partial_jw)|\le (L/N)|w_{j+1}-w_j|,
 \qquad 0\le\beta_N(A)\le Mb.
\end{equation}
Thus $\Gamma_N$ is convex, nondecreasing, $(2L+M)b$-Lipschitz and zero at $0$.

\smallskip\noindent\emph{Linear program and duality.} Fix $\xi\in[0,1]$ and a triple $(u,Q,r)$, and maximize $(\xi-r)_+(y-A(u))-(1-\xi)s$ over $A,y,s$ subject to $A(p^N)=0$, $\operatorname{Lip}_{d_N}A\le1$, $H_w\cdot A-P(w)-D_N^\rho(w)\le s$ for all $w\in\mathscr W_N$, $-Lb\le y\le\min_{q\in Q}A(q^N)$ and $s\le Mb$. By \eqref{eq:4.1}, the extra bounds on $y$ and $s$ preserve the optimum, which is attained at a vertex and is nonnegative by the zero test. Dropping the lower bound on $y$ and upper bound on $s$, linear programming duality shows that \eqref{eq:3.8} holds if and only if each triple admits nonnegative weights on targets, ordered pairs of arguments of $A$ and words, with $\sum_q\mu_q=1$ and
\[
 (\xi-r)_+\sum_{q\in Q}\mu_q(e_{q^N}-e_u)=\sum_{v,v'}\alpha_{v,v'}(e_v-e_{v'})+\sum_{w\in\mathscr W_N}\gamma_wH_w,
\]
\[
 \sum_{w}\gamma_w\le1-\xi,\qquad
 \sum_{v,v'}\alpha_{v,v'}d_N(v,v')+\sum_w\gamma_w\bigl(P(w)+D_N^\rho(w)\bigr)\le z .
\]

For $m+1$ letters set $\Delta w_j=w_{j+1}-w_j$ and let $\iota w$ denote $w(x)$ at equal spacing, where
\[
 0=x_0\le x_1\le\cdots\le x_m\le x_{m+1}=L,\qquad
 w(x)(y)=w_j\quad (x_{j-1}<y<x_j).
\]
Paths $U$ in $\mathcal X_b$ alternate instantaneous changes with finitely many stages of fixed words and speeds, with $R(w)\le b$ and $0\le x_1+s_1t\le\cdots\le x_m+s_mt\le L$ throughout. For $d=v-u$ at speed $s$, set
\begin{equation}\label{eq:4.2}
 \epsilon=|F(v)-F(u)-sd|,\qquad
 P(u,v;s)=|d|\min_i\{(s-\lambda_i(u))_++(\lambda_i(v)-s)_+\}.
\end{equation}
Index $\epsilon_j,P_j$ by cuts, including coincidences, using \eqref{eq:4.2} at $(w_j,w_{j+1};s_j)$. Count each instantaneous change $\Delta U_k$ with multiplicity and for duration $t$ set
\begin{equation}\label{eq:4.3}
 e=\sum_k\|\Delta U_k\|_1+
 \int_0^t\Big(\sum_j\big(2\epsilon_j+P_j\big)+\operatorname{dist}_1(U(\tau), \mathcal X_\rho)\Big)\,\mathrm d\tau.
\end{equation}
Interpolation toward equal spacing separates cuts at vanishing cost, including endpoint corrections. On \emph{chord paths} adjacent letters satisfy \eqref{eq:3.1}. For an $i$-chord of speed $\sigma$, $\epsilon=|s-\sigma|\,|d|$. By separation, Lipschitz continuity and \eqref{eq:3.2},
\begin{equation}\label{eq:4.4}
P(u,v;\sigma)=P_i(u,v),\qquad P_i(u,v)+\epsilon\le 2\epsilon+P(u,v;s).
\end{equation}

For $\alpha\ge0$ and chord paths of arbitrary duration $t\ge0$, set
\begin{equation}\label{eq:4.5}
 E_\alpha(X,Y)=\inf_{X\to Y}(e+\alpha t),\qquad
 E_\alpha(X,Q)=\min_{q\in Q} E_\alpha(X,\boldsymbol q).
\end{equation}
Concatenation and instantaneous changes make $E_\alpha$ subadditive and $1$-Lipschitz in each endpoint. In \eqref{eq:3.7} replace $Q_N^s,R(u)$ by $\overline B_s(p),N_p(X)$. Use $\mathcal X_\delta$ at fixed radii and chord profiles of positive widths locally, keeping $\mathsf K$ inputs constant and individual pairs fixed.

\smallskip\noindent \textbf{Proposition 3.1.} \textit{For each of these classes of triples, uniformly on $[0,1]$,}
\begin{equation}\label{eq:4.6}
 \Gamma_N(\xi)\longrightarrow\Gamma(\xi)=
 \sup_{(X,Q,r),\,\alpha\ge0}\{(\xi-r)_+ E_\alpha(X,Q)-(1-\xi)\alpha\}.
\end{equation}

\smallskip\noindent \textbf{Lemma 3.2.}
\textit{Resolve $u\to v$ near $p$ into signed chords in increasing family order with increments $d_l$, speeds $c_l$, and heights $P_l$ from \eqref{eq:3.2}. If $i$ minimizes $|s-c_i|$,}
\begin{equation}\label{eq:4.7} \sum_{l\ne i}|d_l|+\sum_l |c_l-s|\,|d_l|
 +\left|\sum_lP_l-P(u,v;s)\right|\lesssim\epsilon .
\end{equation}
\textit{The budget increase is $\lesssim\epsilon$. For the time-one Riemann fan $\mathscr R$ and step $J_s(x)=u\mathbf1_{\{x<s\}}+v\mathbf1_{\{x>s\}}$,}
\begin{equation}\label{eq:4.8}
 \|\mathscr R-J_s\|_{L^1(\mathbb R)}\asymp\epsilon+P(u,v;s),
\end{equation}
\textit{with ratio tending to $1/4$ for shrinking expansion chords at their own speed.}

\smallskip\noindent\emph{Proof.}
Here $\|\cdot\|_1$ denotes the $L^1(\mathbb R)$ norm. Uniform independence of chord directions and $F(v)-F(u)=\sum_l c_l d_l$, $d=\sum_l d_l$ imply
\[
 \sum_l|s-c_l|\,|d_l|\lesssim\Big|\sum_l(s-c_l)d_l\Big|=\epsilon .
\]
For $l\ne i$, $|s-c_l|\gtrsim1$, so $\sum_{l\ne i}|d_l|\lesssim\epsilon$, bounding the budget increase. The fan depends Lipschitz continuously on the end states in $L^1(-M,M)$ and equals $J_{c_i}$ elsewhere. Keeping only chord $i$ changes $P(u,v;c_i)$ and $\|\mathscr R-J_{c_i}\|_1$ by $O(\epsilon)$. By \eqref{eq:4.2} and $\|J_s-J_{s'}\|_{L^1(\mathbb R)}=|d|\,|s-s'|$, both $P(u,v;s)$ and $\|\mathscr R-J_s\|_1$ are $|d|$-Lipschitz in $s$. Since $\|\mathscr R-J_s\|_1\ge|\int(\mathscr R-J_s)\,\mathrm dx|=|sd-(F(v)-F(u))|=\epsilon$, only expansion chords remain.

Reversing an expansion chord produces a shock. Thus \eqref{eq:cubic} bounds the endpoint error from the $i$-flow by $O(|d|^3)$, and inversion establishes the same bound for transverse waves. By \eqref{eq:shockexp}, $z(c_i)=1/2+o(1)$ in $z=(x-\lambda_i(u))/(\lambda_i(v)-\lambda_i(u))$. Uniformly for $0\le z\le1$,
\[
 \frac{\mathscr R-u}{|d|}=z\frac{d}{|d|}+o(1),\qquad
 \frac{\|\mathscr R-J_{c_i}\|_1}{P_i(u,v)}=\int_0^1|z-\mathbf1_{\{z>1/2\}}|\,\mathrm dz+o(1)=\tfrac14+o(1).\tag*{$\square$}
\]

\smallskip\noindent\emph{Proof of Proposition 3.1.} \textit{Step 1. Contraction and rounding.} Setting $w_j^\theta=p+(1-\theta)(w_j-p)$ for $0\le\theta<1$ at fixed speeds gives $|w_j^\theta-w_j|\le\theta b$, $R(w^\theta)\le(1-\theta)b$, and shifts averaged Jacobians and eigenvalues by $O(\theta b)$, so
\begin{equation}\label{eq:4.9}
 \sum_j(2\epsilon_j^\theta+P_j^\theta)
 \le\sum_j(2\epsilon_j+P_j)+C\theta b^2 .
\end{equation}

Next, consider at most $N+1$ letters with $R(w)\le b$, $\sum_j\epsilon_j\lesssim Nh$ and $N$ large, and set $\theta b=KNh$. In Lemma~3.2 take $a_j$ from \eqref{eq:3.1} for a minimizing family, round $(1-\theta)(w_1-p)$ and $(1-\theta)a_j$ componentwise on the $h$-grid, and form the chain $\widehat w$ from the translated first letter with speeds $\widehat c_j$. While $|\widehat w_j-w_j^\theta|<\theta b$, we have $|\widehat w_j-w_j|<2\theta b$, so \eqref{eq:4.7} and the $C^1$ parametrization before \eqref{eq:shockexp} imply
\begin{equation}\label{eq:4.10}
 |\Delta\widehat w_j-(1-\theta)\Delta w_j|+
 |s_j-\widehat c_j|\,|\Delta w_j|\lesssim \epsilon_j+h+\theta b|\Delta w_j|.
\end{equation}
Summing \eqref{eq:4.10} over $\ell<j$ with $\sum_\ell|\Delta w_\ell|\le b$ and initial rounding error $O(h)$, we obtain
\[
 |\widehat w_j-w_j^\theta|+\sum_{\ell<j}|\Delta\widehat w_\ell-\Delta w_\ell^\theta|
 \le C(Nh+\theta b^2)=C(K^{-1}+b)\theta b.
\]
Here $C$ depends only on the system and the fixed constant in $\sum_j\epsilon_j\lesssim Nh$, and is independent of $K,b,N$. Take $C(K^{-1}+b)<1/2$. By induction the maximum letter error plus total increment error is $<\theta b$, so $R(\widehat w)<b$.

Cell means do not increase the budget \eqref{eq:3.3} or the distance to $\iota w$. For \eqref{eq:3.5}, scale toward $p$ by the factor $(1-C_nNh/\rho)_+$ before rounding. Thus
\begin{equation}\label{eq:4.11}
 0\le D_N^\rho(w)-\operatorname{dist}_1(\iota w,\mathcal X_\rho)\lesssim LNh .
\end{equation}

\textit{Step 2. Cut averaging.} Let $A_N$ act on $N$-letter words. For $k$ cuts of speeds $\vec c$ ($1\le k\le N$), repeat $w_r$ with positive multiplicity $m_r$ to form $w^{(m)}$. Let $\mathbb E$ average uniformly over multiplicities totaling $N$ on faces and $N+1$ on the full word. For Lipschitz $f$ average uniformly over $\Delta_{k-1}$ and $\Delta_k=\{0<x_1<\cdots<x_k<L\}$ respectively ($\Delta_0$ a point). Writing $H_w^k$ for \eqref{eq:3.4} with $N=k$, we obtain
\begin{equation}\label{eq:4.12}
 H^k_w\cdot\mathbb EA_N=\mathbb E(H^N_{w^{(m)}}\cdot A_N),\qquad
 H^k_w\cdot\mathbb Ef=\mathbb E[\vec c\cdot\nabla_x[f(w(x))]].
\end{equation}
For the first identity, only cuts between distinct letters contribute to $H_{w^{(m)}}^N\cdot A_N$. Fix $S=m_j+m_{j+1}\ge2$ and the other multiplicities. Then
\[
 \sum_{m_j=1}^{S-1}\bigl(A_N(w^{(m-e_{j+1})})-A_N(w^{(m-e_j)})\bigr)
 =A_N\bigl((\partial_{j+1}w)^{(\tilde m)}\bigr)-A_N\bigl((\partial_jw)^{(\tilde m)}\bigr),
\]
where $e_j$ is a coordinate vector, zero multiplicity deletes a letter and $\tilde m$ replaces the pair by $S-1$. Counting compositions gives $(N/L)\binom{N-1}{k-1}/\binom Nk=k/L$. For the second identity,
\[
 \int_{x_{j-1}}^{x_{j+1}}\partial_{x_j}[f(w(x))]\,\mathrm dx_j
 =f\bigl((\partial_{j+1}w)(\hat x_j)\bigr)-f\bigl((\partial_jw)(\hat x_j)\bigr),
\]
where $\hat x_j$ omits cut $j$. The volume ratio is $(k!/L^k)/((k-1)!/L^{k-1})=k/L$ (cf.~\cite{ca,marx,ch,flm}).

\textit{Step 3. Upper bound.} Extend maximizers $A_N$ to $\mathcal X_b$ by McShane in $L^1$. By compactness and \eqref{eq:4.1} on a limsup subsequence, $A_N\to f$ uniformly, $\operatorname{Lip}_{L^1}f\le1$ and $\beta_N(A_N)\to\alpha$. Discrete averages tend to $\Delta_k$-averages. Apply \eqref{eq:4.12} after rounding by \eqref{eq:4.10}. By \eqref{eq:3.6} and \eqref{eq:4.11} the left bound holds for all chord words, equivalently the right for all endpoints:
\begin{equation}\label{eq:4.13}
 \mathbb E[\vec c\cdot\nabla_x[f(w(x))]-\operatorname{dist}_1(w(x),\mathcal X_\rho)]\le\alpha+P(w)
 \quad\Longleftrightarrow\quad f(Y)-f(X)\le E_\alpha(X,Y).
\end{equation}
For $(\Rightarrow)$, let $\Phi$ be the integrand in \eqref{eq:4.13} minus $(\alpha+P(w))$. Repeating $w_r$ inserts $m_r\in\mathbb N_0$ additional cuts in each $(x_{r-1},x_r)$ without changing the profile or height. Integrating out these cuts, we deduce
\[
 \int_{\Delta_k}\Phi(x)\prod_{r=1}^{k+1}\frac{(x_r-x_{r-1})^{m_r}}{m_r!}\,\mathrm dx\le0
 \qquad\text{for all }m_1,\dots,m_{k+1}\in\mathbb N_0.
\]

Bernstein approximation of nonnegative continuous functions on $\overline{\Delta_k}$ implies $\Phi\le0$ a.e. For any $\vec s$, $|\partial_{x_j}f(w(x))|\le|\Delta w_j|$ a.e., so by \eqref{eq:4.4} with $\epsilon_j=|s_j-c_j|\,|\Delta w_j|$,
\[
 \vec s\cdot\nabla_x[f(w(x))]
 \le \vec c\cdot\nabla_x[f(w(x))]+\sum_j\epsilon_j
 \le \alpha+\sum_j(2\epsilon_j+P_j)+\operatorname{dist}_1(w(x),\mathcal X_\rho)\quad\text{a.e.}
\]
Integrate on a.e. line $x+\tau\vec s$, extend by continuity and concatenate, using $\operatorname{Lip}_{L^1}f\le1$ at jumps. Conversely test on $x+\tau\vec c$, divide by $\tau$, let $\tau\downarrow0$ and average over $\Delta_k$. Minimize over $Q$ for \eqref{eq:4.6}.

\textit{Step 4. Lower bound.} Take $f=E_\alpha(X,\cdot)$ from \eqref{eq:4.5} and $A(u)=\mathbb Ef(u(x))-f(\boldsymbol p)$. With common cuts, $|A(u)-A(v)|\le\mathbb E\|u(x)-v(x)\|_1=d_N(u,v)$. Locally the budget distance vanishes. At fixed radii $v\in\mathscr L_{N+1}(\rho)$ implies $v(x)\in\mathcal X_\rho$, so $\mathbb E\operatorname{dist}_1(w(x),\mathcal X_\rho)\le\min_v\mathbb E\|w(x)-v(x)\|_1=D_N^\rho(w)$. Hence $\beta_N(A)\le\alpha$ by \eqref{eq:4.12} and $(\Leftarrow)$ in \eqref{eq:4.13}.

For $N$ letters, $x_j/L\sim\operatorname{Beta}(j,N-j)$ has mean $j/N$ and variance $j(N-j)/(N^2(N+1))\le1/(4N+4)$, so
\[
 |A(u)-(f(\iota u)-f(\boldsymbol p))|\le\mathbb E\|u(x)-\iota u\|_1
 \le\sum_{j=1}^{N-1}\mathbb E|x_j-jL/N|\,|\Delta u_j|\le\frac{Lb}{2\sqrt{N+1}}.
\]
In the local test we repeat the rounded letters in proportion to the cell widths. At fixed radii we round the cell means, using exact means and finite target nets for individual data. Inputs, targets, and ratios therefore converge. Taking suprema and using equicontinuity completes the proof. \hfill$\square$

\Needspace{8\baselineskip}
\section{Recovering the minimum control time}

\subsection{Local estimates for the Cauchy problem}

Enlarge an interval $I$ by $d$ at each end to get $I_d$. Extend $X$ by $p$ ($\widetilde X$) or its traces ($\bar X$).

\smallskip\noindent\textbf{Proposition 4.1.}
\textit{(i) For small data the standard Riemann semigroup $S_t$ on $\mathbb R$ has Liu-admissible single-shock or contact jumps, called standard, a.e. and satisfies}
\begin{equation}\label{eq:5.1}
\begin{aligned}
 \TV_{\mathbb R}(S_tX)&\lesssim\TV_{\mathbb R} X,\qquad \|S_tX-S_sX\|_{L^1(\mathbb R)}\lesssim |t-s|\TV_{\mathbb R} X,\\
 \|S_tX-S_tY\|_{L^1(I)}&\lesssim\|X-Y\|_{L^1(I_{Mt})}.
\end{aligned}
\end{equation}

\smallskip\noindent\textit{(ii) For any process $U$ of budget $\rho$ and times $0\le t<t'\le T$,}
\begin{equation}\label{eq:5.2}
 \|U(t')-U(t)\|_1\le M\rho(t'-t),\qquad
 U(t')|_I=S_{t'-t}\widetilde U(t)|_I ,
\end{equation}
\textit{where the identity requires $I_{M(t'-t)}\Subset(0,L)$ and the estimate holds on $(0,L)$. Conversely, cone agreement implies the weak law and jump condition.}

\smallskip\noindent\textit{(iii) For $X\in\mathcal X_b$ with standard jumps and $h\downarrow0$, there exist step paths $D$ on $[0,h]$ with finitely many freely crossing straight fronts in family bands satisfying}
\begin{equation}\label{eq:5.3} \|D(0)-X\|_1+\|D(h)-S_h\bar X\|_1=o(h),\qquad
 \sup_\tau N_p(D(\tau))\le\mathcal V(X)+o(1).
\end{equation}
\textit{Each front between crossings satisfies $\epsilon+P(u,v;s)=o(|v-u|)$ uniformly. For a.e. $t$, the process slice $X=U(t)$ has standard jumps and this step path satisfies $\|D(h)-U(t+h)\|_1=o(h)$.}

\smallskip\noindent \emph{Proof.} \textit{Step 1. Error bound.}
Section~5.2 proves (i). Let $Y:[u,v]\to\mathcal X_\varepsilon$ have finitely many $L^1$-Lipschitz pieces, with $\varepsilon=\varepsilon(M)$ small. Put $I(s)=I_{M(v-s)}$, $I(u)\Subset(0,L)$. On each piece the extensions agree on $I(s)$, so the semigroup law and \eqref{eq:5.1} imply
\[
 \|S_{v-s-h}\widetilde Y(s+h)-S_{v-s}\widetilde Y(s)\|_{L^1(I)}
 \lesssim\|Y(s+h)-S_h\overline{Y(s)}\|_{L^1(I(s+h))}.
\]
Integrating metric speeds \cite[Eq.~(1.5)]{bd} and adding the jumps $\Delta Y_k$ at $t_k$ via \eqref{eq:5.1}, we obtain
\begin{equation}\label{eq:5.4} \|Y(v)-S_{v-u}\widetilde Y(u)\|_{L^1(I)}
 \lesssim\sum_{t_k\in[u,v]}\|\Delta Y_k\|_1+
 \int_u^v\liminf_{h\downarrow0}
 \frac{\|Y(s+h)-S_h\overline{Y(s)}\|_1}{h}\,\mathrm ds.
\end{equation}
For step paths with distinct fronts, short Riemann fans are disjoint. By \eqref{eq:4.8} and \eqref{eq:4.2} the integrand is $\lesssim\sum_j(\epsilon_j+P_j)$.

\textit{Step 2. Step paths.} Let $A(x)$ average $DF$ on $[X(x-),X(x+)]$, so $D(F\circ X)=A\,DX$ \cite[Rem.~3.98]{afp}. As $h\downarrow0$ exhaust $J_X$ by finite $J_h$ slowly enough that the $3Mh$ neighborhoods are interior, disjoint and of combined $|DX|$-mass $o(1)$ off their centers. Keep centers as singletons and move each side's increment to its outer edge. Elsewhere take cells of length $\le h^2$ sampled at continuity points. For each cell $K$ at site $y_K$ use the eigenbasis of $A(y_K)$:
\[
 DX(K)=\sum_i d_{Ki},\qquad A(y_K)d_{Ki}=c_{Ki}d_{Ki},\qquad
 D(s,x)=X(0+)+\sum_{K,i}d_{Ki}\mathbf1_{\{x>y_K+sc_{Ki}\}} .
\]

The initial $L^1$ error is at most $h^2\TV X+3Mh\,o(1)=o(h)$. Each selected jump travels on one eigenline by the jump law and stays isolated up to $h$. Away from these jumps, atomlessness of $|D^dX|$ and the vanishing omitted jump mass keep the variation on windows of length $O(h)$ uniformly $o(1)$, so $\|D(s)-p\|_\infty\le\|X-p\|_\infty+o(1)$. Off the selected atoms, the projections differ by $o(1)$ from those at the local state, and the triangle inequality for $g$ together with \eqref{eq:3.12} implies
\[
 \sum_{K,i}|d_{Ki}|\le\sum_{x\in J_h}|X(x+)-X(x-)|+\int g_X(\dot X^d)\,\mathrm d|D^dX|+o(1).
\]
Hence $\sup_s N_p(D(s))\le\mathcal V(X)+o(1)$. By vanishing local oscillation and the eigenvector identity, $\epsilon+P(u,v;s)=o(|v-u|)$ uniformly, vanishing at isolated standard jumps. Applying \eqref{eq:5.4} on the line with trace tails and bounded total strength, we deduce $\|D(h)-S_h\bar X\|_1=o(h)$, proving \eqref{eq:5.3}.

\textit{Step 3. Process slices and (ii).} For locally $L^1$-continuous $Y$ with $(\partial_s+\lambda\partial_x)Y=\mu_s\,\mathrm ds$ and locally integrable $\|\mu_s\|_{\mathrm{TV}}$, integration along $(s,x+\lambda s)$ implies
\begin{equation}\label{eq:5.5} \|Y(h,\cdot+\lambda h)-Y(0)\|_{L^1(I)}
 \le\int_0^h|\mu_s|(I+\lambda s)\,\mathrm ds.
\end{equation}
Taking $\lambda=0$ in \eqref{eq:5.5} with $\partial_s U=-D_x(F(U))$ gives $\|U(t')-U(t)\|_1\le M\rho(t'-t)$. By BV slicing, $X=U(t)$ has standard jumps for a.e. $t$. Choose $t$ a Lebesgue point of both boundary traces and, weakly on $[0,L]$, of $s\mapsto|D_x(F(U(s))-BU(s))|$ for a countable dense set of $B$ near $DF(p)$. Extension by the fixed traces of $X$ thus adds boundary masses of integral $o(h)$.

For $|DX|(\partial I)=0$, apply \eqref{eq:5.5} to $U(t+\cdot)-D$ along left eigenrows of $B$. We have $(\partial_s+B\partial_x)D=\sum_{K,i}(B-A(y_K))d_{Ki}\delta_{x=y_K+sc_{Ki}}$. Since initial and boundary errors are $o(h)$ and moving increments within $I_{Mh}$ costs $o(h)$, projecting onto the left eigenrows of $B$ implies
\[\begin{aligned}
 h^{-1}\|U(t+h)-D(h)\|_{L^1(I)}
 &\lesssim h^{-1}\int_0^h|D_x(F(U(t+s))-BU(t+s))|(I_{Mh})\,\mathrm ds\\
 &\quad+\sum_{y_K\in I_{Mh}}\|A(y_K)-B\|\,|DX|(K)+o(1).
\end{aligned}\]
Letting $h\downarrow0$, the averaged measures converge weakly to $|(A-B)DX|$. Since $\|A(y_K)-A(x)\|=o(1)$ on unmoved cells and $|DX|(\partial I)=0$,
\[
 \limsup_{h\downarrow0}h^{-1}\|U(t+h)-D(h)\|_{L^1(I)}
 \lesssim\int_I\|A-B\|\,\mathrm d|DX|.
\]
Summing over a partition of $(0,L)$ and approximating $A$ in $L^1(|DX|)$ by piecewise-constant $B$, we obtain $\|U(t+h)-D(h)\|_1=o(h)$, proving (iii). Substituting $\|U(t+h)-S_h\overline{U(t)}\|_1=o(h)$ into \eqref{eq:5.4} gives the cone identity in (ii). Conversely, on each interior cone the process agrees with a line solution, which satisfies both the weak law and the jump condition. \hfill$\square$

\smallskip\noindent\textbf{Corollary 4.2.}
\textit{For compact $Z\subset\mathcal X_\rho$, fixed-duration processes in $Z$ are compact in uniform $L^1$. For nonempty compact $Q$ with $\boldsymbol q\in Z$ ($q\in Q$), the minimum time $\tau_Z(X,Q)\in[0,\infty]$ from $X$ to $\{\boldsymbol q:q\in Q\}$ within $Z$, taken as $\infty$ if infeasible, is lower semicontinuous in $X$ and attained if finite.}

\smallskip\noindent \emph{Proof.}
For $Y(t)\in\mathcal X_b$ and $0\le t<t'\le T$, allow $L^1$ error $\varepsilon$ in the identity of \eqref{eq:5.2} on $I=(d,L-d)$ with $d=M(t'-t)+\varepsilon$. By \eqref{eq:5.1} on $I$ and the pointwise bound $2b$ outside, even for empty $I$,
\[
 \|Y(t')-Y(t)\|_1\le\varepsilon+\|S_{t'-t}\widetilde Y(t)-Y(t)\|_{L^1(I)}+4bd\lesssim t'-t+\varepsilon.
\]
As $\varepsilon\downarrow0$, compactness of $Z$ allows extraction of a subsequence converging in $L^1$ at a countable dense set of times, hence uniformly on $[0,T]$. Cone agreement passes to the limit by \eqref{eq:5.1} and membership in $Z$ by continuity. Extending each process by its terminal constant in the compact set $Q$ ensures attainment and lower semicontinuity. \hfill$\square$

\subsection{The slice constraint and the minimum time}

In Corollary~4.2 we take the closed, hence compact, set
\begin{equation}\label{eq:5.6} Z=\{X\in \mathcal X_\rho:\inf_{w,x}(\|X-w(x)\|_1+P(w))=0\},
\end{equation}
using real chord words of budget $b$ and positive widths.

\smallskip\noindent \textbf{Proposition 4.3.}
\textit{In $\mathcal X_\rho$, $X\in Z$ implies $\mathcal V(X)\le b$, with equivalence for standard jumps. For processes of positive duration \eqref{eq:3.13} means staying in $Z$. For $X\in\mathcal X_\rho$ and nonempty compact $Q$ with $\boldsymbol q\in Z$ ($q\in Q$) and $E_\alpha$ as in \eqref{eq:4.5}, only the last infimum below drops the chord constraint:}
\begin{equation}\label{eq:5.7} \tau_Z(X,Q)=\lim_{\alpha\downarrow0}E_\alpha(X,Q)/\alpha
 =\min\{T\ge0:\inf_{X\to Q,\ t\le T} e=0\}.
\end{equation}
\textit{Take $\min\varnothing=\infty$. Processes in $Z$ satisfy $E_\alpha(U(0),U(t))\le\alpha t$.}

\smallskip\noindent \emph{Proof.} \textit{Step 1. Characterization of $Z$.}
For $X_k=w_k(x_k)\to X$ in \eqref{eq:5.6} with $P(w_k)\to0$, pass to a subsequence with $R(w_k)\to\liminf_j R(w_j)$ and $|DX_k|\rightharpoonup\mu\ge|DX|$. At a point $x$ with $\mu(\{x\})=0$, shrink intervals $I$ with $\mu(\partial I)=0$. Then $\limsup_k\operatorname{osc}_I X_k\le\mu(I)\to0$. By $L^1$ convergence, nonzero $i$-chord directions in $I$ approach $\pm r_i(X(x))/|r_i(X(x))|$ uniformly in this iterated limit. Since $DX_k(I)\to DX(I)$, \eqref{eq:3.9} and subadditivity imply $g_{X(x)}(DX(I))\le(1+o(1))\mu(I)$. Differentiation with respect to $|D^dX|$ then implies $g_X(\dot X^d)\,|D^dX|\le\mu^d$ for the nonatomic part $\mu^d$. Jumps cost at most the corresponding atoms of $\mu$. Thus by lower semicontinuity, $\mathcal V(X)\le\liminf R(w_k)\le b$.

Conversely, if $\mathcal V(X)\le b$ and $X$ has standard jumps, contract the step paths of Proposition~4.1(iii) toward $p$ by $1-\theta\in(0,1)$ and resolve each jump into coincident chords at unchanged speeds between crossings. By \eqref{eq:4.9} and \eqref{eq:4.7},
\[
 R(w)\le (1-\theta)b+C\theta b^2+o(1)<b,\qquad
 \sum_j(2\epsilon_j+P_j)\le C\theta b^2+o(1).
\]
Separate cuts and let $h\downarrow0$ then $\theta\downarrow0$. Regular slices converge in $L^1$ to $X$ with vanishing height by \eqref{eq:4.4}, so $X\in Z$. For processes use closedness and standard jumps on a.e. slice.

\textit{Step 2. Upper bound.} For a process $U$ in $Z$, match contracted paths to $(1-\theta)U+\theta p$ at both ends with cost $o(h)$ for a.e. $t$ by Proposition~4.1(iii). Bounded speeds keep the distance to $\mathcal X_\rho$ at $O(h)$, costing $O(h^2)$. By Vitali, finitely many disjoint steps of cost $\le(C\theta b^2+\varepsilon)h$ miss length $\le\varepsilon$ in $[0,T]$. Bridge gaps by \eqref{eq:5.2} and undo contraction to obtain
\[
 \inf_{U(0)\to U(T),\,t\le T}e\le (C\theta b^2+\varepsilon)T+M\rho\varepsilon+2L\rho\theta .
\]
Letting $\varepsilon,\theta\downarrow0$ gives zero infimum and $E_\alpha(U(0),U(T))\le\alpha T$.

\textit{Step 3. Lower bound.} Consider paths $X\to Q$ with $t_k\le T$ and $e_k\to0$. Separate the cuts and wait at the targets until $T$. By \eqref{eq:5.4}, the cone errors vanish. Applying the compactness argument of Corollary~4.2 first in $\mathcal X_b$, we extract a subsequence converging uniformly in $L^1$ to a process ending in $Q$. Along a further subsequence, the integrand in \eqref{eq:4.3} tends to zero a.e., and Step~1 together with \eqref{eq:4.7} and \eqref{eq:4.9} places the limit in $Z$ a.e., hence everywhere. Thus $\tau_Z\le T$.

Finally, for any $0<T<\tau_Z$ we have $\eta_T:=\inf_{X\to Q,\,t\le T}e>0$. Whenever $\alpha\le\eta_T/T$, every path satisfies $e+\alpha t\ge\min(\eta_T,\alpha T)=\alpha T$, proving \eqref{eq:5.7}. \hfill$\square$

\subsection{Proof of Theorems~2.2--2.3 and time bounds}

Averaging squares over independent signs in \eqref{eq:3.9} implies $\kappa(p)^2\ge\sum_i|r_i(p)|^2|\ell_i(p)|^2\ge n$ by duality. For $n>1$ take $C=\operatorname{Lip}\kappa$ locally. If $C\rho\le\kappa(p)-1$ and $A=\|X-p\|_\infty$,
\[
 \mathcal V(X)\le A+(\kappa(p)+CA)(\rho-A)\le\kappa(p)\rho\qquad(X\in\mathcal X_\rho).
\]
For scalars $\mathcal V=N_p$. Trace extension, mollification and Proposition~4.3 show that $Z=\mathcal X_\rho$ whenever $b\ge\kappa(p)\rho$.

By \eqref{eq:4.6}, $\Gamma(\xi)=0$ if and only if $(\xi-r)E_\alpha(X,Q)/\alpha\le1-\xi$ for all triples with $r<\xi$ and all $\alpha>0$. By monotonicity and \eqref{eq:5.7}, the supremum of $E_\alpha/\alpha$ equals $\tau_Z$. Solving for $\xi$ with the convention $1/(1+\infty)=0$, we obtain
\begin{equation}\label{eq:bottom}
 \sup\{\xi\in[0,1]:\Gamma(\xi)=0\}=\inf_{(X,Q,r)}\left(r+\frac{1-r}{1+\tau_Z(X,Q)}\right).
\end{equation}
At fixed radii $r=0$, hence $a^\#=1/(1+\sup\tau_Z)$. Waiting at the target proves Theorem~2.3 and \eqref{eq:3.11}, also for individual data.

Locally, $\Gamma(\xi)=0$ with $\xi>r_0>0$ implies $\tau_Z\le(1-\xi)/(\xi-r_0)$ for $r\le r_0$. Conversely $\tau_Z\le T$ there implies $\ell^\#(b)\ge\min\{r_0,1/(1+T)\}$ by \eqref{eq:bottom}. Thus control within $\rho\le b/\kappa(p)$ gives positivity since $\mathcal X_\rho$ lies in the local $Z$. Conversely, $\sup_{r\le a}\tau_Z(X,Q)<\infty$ for some $a>0$ extends to radius $ba/\kappa(p)$ by chord approximation \eqref{eq:5.6} at budget $ba$ and Corollary~4.2, retaining constant inputs for $\mathsf K$. Thus arbitrarily small $b$ with $\ell^\#(b)>0$ suffice.

If free times were unbounded on every small ball, pack rescaled inputs $v_j$ of minimal free times $T_j$ on disjoint $I_j\subset(0,L)$ with
\[
 |I_j|=L2^{-j},\qquad N_p(v_j)\le\varepsilon 2^{-j},\qquad T_j>j2^j,\quad j\ge1 .
\]
Joins add at most $2\varepsilon$ to variation, keeping the budget at most $4\varepsilon$. For small $\varepsilon$, rescaling one transfer of duration $T$ on each $I_j$ would steer $v_j$ in $2^jT$, impossible for $j>T$. Finally, given $\rho$, choose input radius $\rho_1$ for $\mathsf K$ within $\rho$. Apply $\mathsf C_0$ within $\rho_1$ and then $\mathsf K$. Restriction proves the converse and completes Theorem~2.2(a),(b).

We next discretize $\tau_Z$ and estimate the dependence on the budget.

\smallskip\noindent\textbf{Proposition 4.4.}
\textit{In Corollary~4.2, steer $X$ to $Q$ in steps of length $0<h<L/(5M)$ after one uncounted step in $[0,h]$, requiring each step $Y\to Y'$ of duration $s$ to satisfy
\[
 Y'\in Z,\qquad Y'=S_s\widetilde Y\quad\text{on }(2Mh,L-2Mh).
\]
The minimum count $k_h\in\mathbb N_0\cup\{\infty\}$, taken as $\infty$ if infeasible, satisfies for every integer $m\ge2$}
\begin{equation}\label{eq:5.8}
 hk_h\le (h/m)k_{h/m}\le\tau_Z(X,Q),\qquad
 \lim_{h\downarrow0}hk_h=\tau_Z(X,Q).
\end{equation}

\smallskip\noindent\emph{Proof.}
Sampling a process at spacing $h/m$ gives $(h/m)k_{h/m}\le\tau_Z$. Grouping $m$ steps backward requires margin $2Mh/m+M(h-h/m)\le2Mh$, while holding a state constant at a node adds margin at most $3Mh$ and error $O(h)$ by \eqref{eq:5.1}. Applying the compactness argument of Corollary~4.2 along a sequence realizing the lower limit establishes \eqref{eq:5.8}. \hfill$\square$

\smallskip\noindent \textbf{Proposition 4.5.}
\textit{For prescribed targets both uniform times $T_K,T_C$ are infinite at full radius $\delta=\rho$. For nonzero speeds and small $0<\delta<\rho$,}
\begin{equation}\label{eq:prop45}T_K<\infty,\qquad T_C<\infty\ \Longleftrightarrow\ T_0<\infty,\qquad T_C\lesssim T_0+L\Bigl(1+\log\frac{\rho}{\rho-\delta}\Bigr).
\end{equation}

\smallskip\noindent\emph{Proof.}
Set $m(t)=L^{-1}\int_0^L(U(t,x)-p)\,\mathrm dx$. Integrating \eqref{eq:1.1} gives $Lm'(t)=F(U(t,0+))-F(U(t,L-))$, so
\begin{equation}\label{eq:logmargin}
\begin{aligned}
 L|m'(t)|&\le M|U(t,L-)-U(t,0+)|\le M\TV U(t)\\
 &\le M(\rho-\|U(t)-p\|_\infty)\le M(\rho-|m(t)|).
\end{aligned}
\end{equation}
Hence either $\rho-|m(t)|\equiv0$, which forces $\TV U\equiv0$ and constancy so that $T_K=T_C=\infty$ at $\delta=\rho$, or else $|\tfrac{\mathrm d}{\mathrm dt}\log(\rho-|m(t)|)|\le M/L$.

For $0<c<\min_i|\lambda_i(p)|$, nearby constants admit a transfer $a\to z$ with
\[
 T\le 2L/c,\qquad \sup_t N_p(U(t))\le\max(|a-p|,|z-p|)+C_1|a-z| ,
\]
by matching waves of negative speed from $a$ and of positive speed from $z$ via eigenframe inversion, sending fans first from $x=L$, then from $x=0$. Move radially toward $p$ by $\min\{|a-p|,(\rho-|a-p|)/C_1\}$. The next state $a^\prime$ respects the budget and $\rho-|a^\prime-p|=\min\{\rho,(1+1/C_1)(\rho-|a-p|)\}$. Traverse the target's nodes in reverse order using fresh transfers. For finite $T_0$, \eqref{eq:logmargin} leaves $\rho-|m(T_0)|\ge(\rho-\delta)e^{-MT_0/L}$ at free arrival. Thus $O(1+MT_0/L+\log(\rho/(\rho-\delta)))$ steps suffice, proving \eqref{eq:prop45}. \hfill$\square$

\section{Wave interactions and local comparison}

\subsection{Interaction estimates}

Normalize Lax curves \cite{lax} as in Section~2.1 and expand uniformly as total strength vanishes. Set $g_i=D\lambda_i r_i$ and $C^j_{il}=\ell_j D^2F[r_i,r_l]$. Differentiating $DF\,r_i=\lambda_i r_i$ along $r_l$ and applying $\ell_j$ for $j\ne i$, we obtain
\[
 (\lambda_i-\lambda_j)\ell_j Dr_i r_l=C^j_{il}.
\]
Set $l=i$ or subtract the swapped identity using symmetry of the Hessian to obtain
\begin{equation}\label{eq:6.1}
 \ell_jDr_ir_i=\frac{C^j_{ii}}{\lambda_i-\lambda_j}\ (j\ne i),\qquad
 \ell_j[r_i,r_l]=\frac{(\lambda_i-\lambda_l)C^j_{il}}{(\lambda_l-\lambda_j)(\lambda_i-\lambda_j)}\ (i,j,l\ \text{distinct}),
\end{equation}
where $[r_i,r_l]=Dr_lr_i-Dr_ir_l$. For $i>l$, positive rescaling and spatial reflection, which reverses family order and negates the fields, preserve the signs of $C^j_{ii}$ and $\ell_j[r_i,r_l]$.

By simplicity and implicit inversion the averaged Jacobian on the chord in \eqref{eq:3.1} has a $C^1$ eigenpair $(R_i,\sigma_i)$ with $X_iR_i=1$. At $a=0$ the matrix derivative is $D^2F(P)[r_i,\cdot]/2$. Differentiating the normalized eigenpair therefore shows
\begin{equation}\label{eq:shockexp}
 \mathscr S_i(a,P)=P+aR_i,\qquad R_i(0,P)=r_i(P),\qquad
 2\partial_a(R_i,\sigma_i)(0,P)=(Dr_ir_i,g_i)(P).
\end{equation}
For the Lax curve $\Psi_i$, we use the Hugoniot branch for GN shocks and the flow of $r_i$ for LD waves and GN expansions. The secant slope $(\Psi_i(a,P)-P)/a$ remains $C^1$, and Taylor expansion implies
\begin{equation}\label{eq:commut}
 \Psi_l(b,\Psi_i(a,P))-\Psi_i(a,\Psi_l(b,P))=ab([r_i,r_l](P)+o(1)).
\end{equation}
The endpoint map has invertible derivative $[r_1,\dots,r_n]$ at zero strength.

For consecutive GN $i$-shocks $P=P_0\to P_1\to\dots\to P_m=T$ with increments $P_k-P_{k-1}=-a_kD_k$ ($a_k>0$) as in \eqref{eq:3.1} and speeds $s_k$, put $H=\sum_k a_k$ and $s=\sum_k a_ks_k/H$. Since $F(P_k)-F(P_{k-1})=-a_k s_k D_k$, summing over $k$ gives
\begin{equation}\label{eq:6.2}
 s(T-P)-F(T)+F(P)=\sum_k a_k(s_k-s)D_k
 =\sum_{k<l}\frac{a_ka_l}H(s_k-s_l)(D_k-D_l).
\end{equation}
Resolve $P\to T$ into an $i$-shock of direction $R$ ($X_iR=1$) and transverse waves of strengths $b_j$. The left side of \eqref{eq:6.2} lies in $\ker X_i$. Projecting its wave decomposition by $I-RX_i$ removes the shock and leaves columns $(\lambda_i-\lambda_j)(r_j-r_iX_ir_j)+o(1)$ multiplying $b_j$. Their inverse rows on $\ker X_i$ are $\ell_j/(\lambda_i-\lambda_j)+o(1)$.

With midpoint positions $\mu_k=\sum_{r<k}a_r+\tfrac12 a_k\in[0,H]$ and coefficients evaluated at $P=P_0$, we have $s_k-s_l=(\mu_l-\mu_k)(g_i+o(1))$ and $D_k-D_l=(\mu_l-\mu_k)(Dr_ir_i+o(1))$. Since
\[
 \sum_{k<l}\frac{a_ka_l}H(\mu_l-\mu_k)^2
 =\sum_k a_k\Bigl(\mu_k-\frac H2\Bigr)^2
 =\int_0^H\Bigl(t-\frac H2\Bigr)^2\,\mathrm dt-\sum_k\int_{-a_k/2}^{a_k/2}\tau^2\,\mathrm d\tau
 =\frac{H^3-\sum_k a_k^3}{12},
\]
applying \eqref{eq:6.1} yields
\begin{equation}\label{eq:6.3}
 b_j=\frac{H^3-\sum_k a_k^3}{12}
 \left(\frac{g_iC^j_{ii}}{(\lambda_i-\lambda_j)^2}+o(1)\right),\qquad j\ne i .
\end{equation}
By projection onto $X_i$ the longitudinal error is $\lesssim\sum_{j\ne i}|b_j|$. Applying \eqref{eq:6.3} to two shocks, and then to $m$-step equal subdivisions converging to the $r_i$-flow $V(t)$ from $P$, gives
\begin{equation}\label{eq:cubic}
 |\Psi_i(b,\Psi_i(a,P))-\Psi_i(a+b,P)|\lesssim |ab|(|a|+|b|),\qquad
 |V(-t)-\mathscr S_i(-t,P)|\lesssim t^3\quad(t\ge0).
\end{equation}
For opposite signs, split off equal lengths. The residual after cancellation is $O(t^3)$ since $|\Psi_i(\mp t,\Psi_i(\pm t,P))-P|\lesssim t^3$ for $t\ge0$ by the flow law and the second bound.

\subsection{Front tracking and local comparison}

\smallskip\noindent\textbf{Proposition 5.1.}
\textit{For small data let $U^\nu$ be the finite front-tracking approximations below with $X^\nu=U^\nu(0)\to X$ in $L^1_{\mathrm{loc}}(\mathbb R)$ and $\TV_{\mathbb R} X^\nu\le\TV_{\mathbb R} X+o(1)$. Then $U^\nu(t)\to S_tX$ as $\nu\downarrow0$ locally in $L^1$, uniformly on bounded time intervals. Convergence is global in space for common constant tails outside a fixed interval. For a physical front $j$ of family $i_j$ use $a_j=X_{i_j}(u^+-u^-)$ and \eqref{eq:4.2}. On auxiliary fronts we set $|a_j|=|u^+-u^-|$. At regular $t$ let $\mathcal F_{\mathrm{rar}},\mathcal F_{\mathrm{aux}},\mathcal F_{\mathrm{phys}}$ index rarefaction, auxiliary and physical fronts. With the maximum taken as zero if there are no rarefactions,}
\begin{equation}\label{eq:prop51}
 \sum_j |a_j|\le C\TV_{\mathbb R} X+o(1),\qquad
 \max_{j\in\mathcal F_{\mathrm{rar}}}|a_j|+\sum_{j\in\mathcal F_{\mathrm{aux}}}|a_j|+\sum_{j\in\mathcal F_{\mathrm{phys}}}\epsilon_j\lesssim\nu.
\end{equation}

\smallskip\noindent\emph{Proof of Propositions~4.1(i) and~5.1.} \textit{Step 1. Construction and convergence.}
Split new GN expansions into fronts of size $\le\nu$, and perturb chord or final expansion speeds within $\nu$ while preserving family bands and strict adjacent order. Retain maximal portions by family and sign without splitting survivors. Assign each initial portion weight $2$. At an interaction of incoming sizes $A,B$, let $m$ be the product of the two fronts' minimum portion weights and assign new births weight $\min(m,\nu^{-1})$.

Use exact Riemann solvers for $m<\nu^{-1}$. Otherwise commute or merge and put the remainder in an auxiliary front of fixed speed above physical speeds but below $M$, crossing without changing physical strengths. By \eqref{eq:commut} and \eqref{eq:cubic}, weighted births including growth are $\lesssim mAB$. Pairs of portions meet at most once, since they stay merged or separate in order. At an exact interaction each new weight exceeds both parent minima. Induction on integer weight gives only finitely many portions below cutoff and thus finitely many exact collisions. In every other interaction, either physical fronts cross or merge without exact resolution, or an auxiliary front overtakes a physical front.

To bound the total wave strength, index all interactions through $t$, including auxiliary crossings, by $\gamma\in\mathcal C(t)$ with sizes $A_\gamma,B_\gamma$ and weight product $m_\gamma$. Let $\mathcal Z(t)$ count twice the initial strength $V=\sum_j|a_j(0+)|$ plus all weighted births through $t$, counting growth once even for vanished portions. Then
\begin{equation}\label{eq:6.4}
 2V+\nu^{-1}\sum_{j\in\mathcal F_{\mathrm{aux}}}|a_j|\le \mathcal Z(t)\le2V+C_0\sum_{\gamma\in\mathcal C(t)}m_\gamma A_\gamma B_\gamma\le2V+\tfrac {C_0}2 \mathcal Z(t)^2,\qquad \mathcal Z(t)\le4V.
\end{equation}
Indeed, for $0<V<1/(4C_0)$, if $\mathcal Z$ first reached or exceeded $4V$ at $t$, we would have $\mathcal Z(t)\le2V+C_0\mathcal Z(t-)^2/2<4V$. Cancellations shorten expansions, and counting crossing pairs bounds growth by $e^{C\mathcal Z}$. For compact perturbations, \cite[Thm.~2.1, Lemma~3.1]{bh} implies \eqref{eq:5.4} on $\mathbb R$, and \eqref{eq:4.8} bounds fan and speed errors by $O(\nu V)$ per unit time, proving convergence \cite{glimm,b,liuyang,bb} and preserving the variation and time bounds.

\textit{Step 2. $L^1$ comparison.} For diagrams $u,v$ \cite{bly}, use eigenpairs $(R_i(u,v),s_i(u,v))$ of the Jacobian averaged from $u$ to $v$, which agree with \eqref{eq:shockexp} along chords. Take $K$ large and data small so that $K|q_i|\le1$ and $K|a|\le1$ on every front of strength $a$. Set
\[
 X_iR_i=1,\qquad v-u=\sum_i q_i R_i,\qquad W_i=1+K \mathcal A_i\le2,\qquad L_i=W_i\operatorname{sgn}q_i.
\]
Here $\mathcal A_i$ sums absolute physical strengths in both diagrams with higher families to the left and lower to the right, together with family-$i$ fronts to the left in $v$ and to the right in $u$ when $q_i>0$, the reversed sides when $q_i<0$, and no family-$i$ fronts when $q_i=0$ with $\operatorname{sgn}0=0$, plus all future physical births and growth. For smooth cutoffs $\varphi\ge0$, we prove
\begin{equation}\label{eq:cutoff}
 \frac{\mathrm d}{\mathrm dt}\int\varphi\sum_i W_i|q_i|\,\mathrm dx
 \le\int\sum_i W_i|q_i|(\varphi_t+s_i\varphi_x)\,\mathrm dx+C\nu\|\varphi\|_\infty .
\end{equation}

At each interaction vertex, the total strength of future births drops by at least all new strength, so the functional cannot increase. Auxiliary fronts contribute $O(|a|)$ with $\sum|a|\lesssim\nu$. Writing $[f]=f^+-f^-$, a physical $k$-front of $v$ with speed $\sigma$ and strength $a$ contributes
\[
 \varphi\sum_i[L_iT_i]=\varphi\sum_i\bigl(L_i^+[T_i]+[L_i]T_i^-\bigr),\qquad
 T_i=(s_i-\sigma)q_i,\qquad \sum_i T_iR_i=F(v)-F(u)-\sigma(v-u).
\]
Since $[F(v)-\sigma v]=O(\nu|a|)$ and $[R_i]=O(|a|)$, the last identity implies $\sum_i[T_i]R_i^+=O(\nu|a|)-\sum_i T_i^-[R_i]$. Set $T=(T_i)$ and $E:=|a|(|T^-|+\nu)$. Basis inversion proves the first of the following bounds, both uniform in $K$:
\[
 |[T]|\lesssim E,\qquad [L_i]T_i^-\le-K|a|\,|T_i^-|+O(E).
\]
By $|L_i^+|\le2$, $|\sum_i L_i^+[T_i]|\lesssim E$. If $q_i^-=0$, $q_i^+=0$, or $q_i^-q_i^+<0$ with $i\ne k$, then $|T_i^-|\lesssim E$. Otherwise, for $i\ne k$, the definition of $\mathcal A_i$ ensures $[L_i]T_i^-=-K|a|\,|T_i^-|$.

For $i=k$, use $q^+$ as coordinates for $u$ at fixed $v^\pm$. Speed separation implies $|q^+_{\ne k}|\lesssim |T^-|+|a|\nu$. On the axis $q^+_{\ne k}=0$, where $q^+=0$ corresponds to $u=v^+$, symmetry implies
\[
 \left.s_k^-\right|_{q^+=0}=\sigma+O(\nu),\qquad \partial_{q_k^+}s_k^-=-g_k(v^+)/2+o(1),\qquad |s_k^--\sigma|\lesssim\nu\quad\text{for LD}.
\]
Integrating in $q_k^+$ and restoring $q^+_{\ne k}$, we obtain
\[
 T_k^-=-\beta q_k^-q_k^++O(|q_k^-|(|T^-|+\nu)),\qquad 0\le\beta\lesssim 1,\qquad \beta=0\ \text{for LD}.
\]
We now verify the second bound in all three sign regimes for $q_k^\pm$. For $q_k^-q_k^+>0$, we have $[L_k]=K|a|$ and the leading term is nonpositive, so $K|q_k^-|\le1$ implies
\[
 [L_k]T_k^-=-K|a|\,|T_k^-|+O\bigl(K|a|\,|q_k^-|(|T^-|+\nu)\bigr)
 =-K|a|\,|T_k^-|+O(E).
\]
At sign changes, $|q_k^\pm|\le|[q_k]|\lesssim|a|$ since $[q_k]/a=1+o(1)$. For $q_k^->0>q_k^+$, the leading term is nonnegative and $[L_k]=-(W_k^++W_k^-)\le-2$, whence $K|a|\le1$ implies
\[
 [L_k]T_k^-\le-2|T_k^-|+O(E)\le-K|a|\,|T_k^-|+O(E).
\]
For $q_k^-<0<q_k^+$, $a>0$ is an expansion or contact, so $\beta|a|\lesssim\nu$ and $|T_k^-|\lesssim E$.
Summing over $i$ with a common constant $C$ independent of $K$, we deduce
\[
 \sum_i[L_iT_i]\le-(K-C)|a|\sum_i|T_i^-|+C\nu|a|\le C\nu|a|,\qquad K\ge C.
\]
Swapping $u,v$ treats fronts of $u$. For coincident fronts, the intermediate flux terms cancel in the sum.

\textit{Step 3. Projection.} By \eqref{eq:cutoff} with inward cutoffs of speed $M$, \eqref{eq:5.1} follows. For bounded $I$, compare with approximations of $X$ cut off to $p$ outside $I_{MT}$. Letting their mesh tend to zero shows $\|U^\nu(t)-S_tX\|_{L^1(I)}\lesssim\|X^\nu-X\|_{L^1(I_{MT})}+\nu T$ for $0\le t\le T$.

To prepare for Proposition~2.5, note that $P\,DF(u)=DG(Pu)P$ and simplicity imply $Pr_i(u)=0$ locally for fiber families, defined by $Pr_i(p)=0$. By $PF=G\circ P$, waves of each visible family project to waves of a quotient family $\hat i$. Taking $X_i=\widehat X_{\hat i}P$ preserves visible strengths $X_i(v-u)=\widehat X_{\hat i}(Pv-Pu)$ and births, while fiber waves disappear. Comparison for the quotient semigroup $\widehat S_t$ then yields
\[
 PS_tX=\widehat S_t(PX),\qquad
 \ker P=\operatorname{span}\{R_i(u,v):i\text{ is a fiber family}\}.
\]
Choose $c$ strictly below all fiber speeds and their local averages, and take cutoffs supported inside $(-L_0+Mt,ct)$. At $x=ct$ only modes with $s_i<c$ can contribute positively. They are all visible. Equal limiting projections force visible coefficients $q_i\to0$ locally in $L^1$ at fixed cutoff width. Shrinking the cutoff width and letting $L_0\to\infty$ gives
\begin{equation}\label{eq:6.5}
 PX=PY,\quad X=Y\text{ on }x<0
 \quad\Longrightarrow\quad S_tX=S_tY\text{ on }x<ct .
\end{equation}
This completes the proof of Propositions~4.1(i) and~5.1. \hfill$\square$

\smallskip\noindent\emph{Proof of Proposition~2.5.}
In coordinates $P(z,w)=z$, speed separation preserves GN/LD types. A linear lift of the initial data followed by projection of the process transfers $\mathsf C,\mathsf C_0,\mathsf K$ to the quotient. For lifting, reflect space if needed so all fiber speeds exceed $c>0$, and set $h=L/c$ on $I=(0,L)$. Extending inputs by boundary traces and rescaling produces a quotient transfer $\zeta$ on $I_{Mh}$. At each step, extend $\zeta(t)$ from $I_{Mh}$ to $\mathbb R$ by its endpoint traces. Using $\mathcal R(z)=(z,w_*)$ with fixed target fiber $w_*$, take $U(t)$ on $I$ and the lift $\mathcal R$ of this extension on $\mathbb R\setminus I$ as the line datum. Since this datum and the lift of the extended $\zeta(t)$ project identically and agree on $x<0$, the projection identity above and \eqref{eq:6.5}, together with \eqref{eq:5.2} on compact subintervals of $I$, imply
\[
 PU(t+s)=\zeta(t+s)\quad(0\le s\le h),\qquad U(t+h)=S_h(\mathcal R\zeta(t))\quad\text{on }I .
\]
For free targets we take $w_*$ to be the base fiber. Because earlier fibers exit $I$ within time $h$, the bounds in Proposition~4.1 are uniform across steps. Holding the quotient target constant for one further step of duration $h$ produces the constant lift $(q,w_*)$. \hfill$\square$

\section{Planar geometry and sufficiency}

\subsection{An exact planar sign rule}

Temple \cite{temple} studied coincidence of shock and rarefaction curves on invariant manifolds. Here a single straight arc suffices. With the orientation of Theorem~2.1, \eqref{eq:6.1} implies for $j\ne i$ that $K_i=-C^j_{ii}/(\lambda_2-\lambda_1)$.

In coordinates centered at $p$ with basis $(r_i(p),r_j(p))$, we have $(r_j)_2>0$ locally. Set $a=(r_j)_1/(r_j)_2$, solve $x_y=a(x,y)$ with $x(\xi,0)=\xi$, and note that $(1,-a)$ is a left $i$-eigenvector. Differentiating $DF\,(a,1)^\top=\lambda_j(a,1)^\top$ in $x$ and applying $(1,-a)$ gives $(\lambda_i-\lambda_j)a_x+(1,-a)\partial_x(DF)\,(a,1)^\top=0$, i.e., $a_x=(\lambda_j-\lambda_i)^{-1}(1,-a)\tfrac{\mathrm d}{\mathrm dt}F_x$ along $x=x(\xi,t)$, so differentiating $x_y=a$ in $\xi$ implies
\[
 \log x_\xi=\int_0^y a_x\,\mathrm dt
 =\int_0^y\frac{(1,-a)}{\lambda_j-\lambda_i}\,\mathrm d F_x .
\]
Both factors are $C^1$. Integrating the difference quotient of $\mathrm d F_x$ by parts before passing to the limit uses only first derivatives in $\xi$, so $x\in C^2$. Inverting $(\xi,y)\mapsto(x(\xi,y),y)$ defines a $C^2$ Riemann invariant $w_i=\xi$ with $Dw_i(p)=\ell_i(p)$.

\smallskip\noindent\textbf{Lemma 6.1.}
\textit{Fix either end of an $i$-chord of strength $d$. If $C^j_{ii}\le0$ along the corresponding Hugoniot arc, then the slope of the free end satisfies}
\[
 -Cd^2\le\frac{\mathrm dw_j}{\mathrm dw_i}\le0,
\]
\textit{with equality on the right for $d\ne0$ only if the arc is straight. If instead $C^j_{ii}>0$ throughout the arc, the slope is positive at nonzero strength.}

\smallskip\noindent \emph{Proof.}
Fix $P$, parametrize the free end $E(d)$ with $X_i E'=1$, and set $G(d)=\ell_j(E)(E-P)$. Differentiating $F(E)-F(P)=s(E-P)$ implies $(DF(E)-sI)E'=s'(E-P)$, so $E'=r_i+O(G)$ and the first identity below follows upon applying $\ell_j(E)$. Since $E-P=dr_i+O(G)$ and $(D\ell_j[E'])r_i=-\ell_j Dr_i[E']=-C^j_{ii}/(\lambda_i-\lambda_j)+O(G)$ by \eqref{eq:6.1}, differentiating $G$ along $d=\pm t$ for $t\ge0$ leads to
\begin{equation}\label{eq:7.1}
 (\lambda_j-s)\ell_j E'=s'G,\qquad
 \frac{\mathrm d}{\mathrm dt}G(\pm t)
 = t\,\frac{C^j_{ii}}{\lambda_j-\lambda_i}\bigg|_{E(\pm t)}+O(1)G(\pm t).
\end{equation}

Multiplying by a positive integrating factor shows that $|G(\pm t)|\lesssim t^2$ and that $G$ inherits the sign of $C^j_{ii}/(\lambda_j-\lambda_i)$. Since $\lambda_j-s$ and $\lambda_j-\lambda_i$ share one sign, $s'>0$, and $Dw_j$ is a positive multiple of $\ell_j$, by \eqref{eq:7.1} the slope $\mathrm dw_j/\mathrm dw_i$ has the sign of $C^j_{ii}$ and is $O(d^2)$. If $C^j_{ii}\le0$ and $\mathrm dw_j/\mathrm dw_i=0$ at $d\ne0$, then $G\equiv0$ on the arc, so $\ell_j(E(d))(E(d)-P)\equiv0$ and $E'=(E-P)/d$, meaning that the arc is a straight segment. Interchanging the two endpoints proves the remaining case. \hfill$\square$

With $K_j\ge0$ (i.e., $C^i_{jj}\le0$) and no straight $j$-arcs, family-$j$ shocks ($v_j<u_j$) raise $w_i$. For $u\to v$, write $u_i=w_i(u)$ and solve for $v_i$ in terms of $(u_i,u_j,v_j)$:
\begin{equation}\label{eq:7.2}
 a=|v_j-u_j|>0,\qquad \partial_{u_i}v_i=1+o(a),\qquad \partial_{u_j}v_i,\ -\partial_{v_j}v_i\in(0,Ca^2].
\end{equation}
Indeed, averaging $Dw$ along the chord shows that $(w(v)-w(u))/(v_j-u_j)$ is $C^1$ and equals the standard basis vector $e_j$ at $a=0$, giving $\partial_{u_i}v_i=1+o(a)$. Applying Lemma~6.1 at the terminal end $v$ and implicitly at the initial end $u$ gives the last two bounds.

\smallskip\noindent\textbf{Lemma 6.2.}
\textit{For $i$-shock chains the outgoing transverse strength $b_j$ in \eqref{eq:6.3} inherits any weak sign of $C^j_{ii}$. For at least two shocks,}
\[
 b_j<0\quad\text{if }K_i\ge0\text{ and family }i\text{ has no straight arcs},\qquad
 b_j>0\quad\text{where }K_i<0 .
\]
\textit{In either case, two shocks of size $\ge\varepsilon>0$ ensure uniform strictness $|b_j|\ge m(\varepsilon)>0$ on compact subpatches. On straight segments chains reduce to one shock.}

\smallskip\noindent\emph{Proof.}
At $P_k$, \eqref{eq:7.1} applied with either neighbor fixed shows that $\ell_j(P_k)(D_{k+1}-D_k)$ has the sign of $C^j_{ii}/(\lambda_j-\lambda_i)$, strictly under either strictness hypothesis. On the line $\ker X_i$ the inverse row after \eqref{eq:6.2} is a positive multiple of $\ell_j(P_k)/(\lambda_i-\lambda_j)$. Use $D_k-D_l=-\sum_{r=k}^{l-1}(D_{r+1}-D_r)$ and $s_k>s_l$ for $k<l$. Two shocks of size $\ge\varepsilon$ keep the tilt and speed gap uniformly positive in modulus by compactness and Lax admissibility. On straight segments all $D_k$ coincide. \hfill$\square$

\subsection{Steering in at most four traversals}

For budget $b$, take $H_0=L/c$ as in Theorem~2.1, bands $B_i$ about $\lambda_i(p)$ and $0<\eta<L$ with
\[
 (L+\eta)/H_0<\inf_{\lambda\in B_i}|\lambda|,\qquad H_0\operatorname{diam}B_i<\eta .
\]

\smallskip\noindent \textbf{Lemma 6.3.}
\textit{For small $X$ and each nearby target $q$, extend the data on both sides by boundary traces for distance $\eta$, then by a suitable constant $z$. On $(0,L)$ the line solution $U$ satisfies $\int_0^L U(H_0,x)\,\mathrm dx=Lq$ and}
\[
 \sup_{0\le t\le H_0} N_q(U(t))\lesssim N_q(X),\qquad N_q(U(H_0))\lesssim(\TV X)^3 .
\]
\textit{For constants or finite staircases increasing along one rarefaction curve, $U(H_0)=\boldsymbol q$ on $(0,L)$.}

\smallskip\noindent\emph{Proof.}
For $|z-q|\le r:=N_q(X)$, Proposition~4.1 implies $\sup_{0\le t\le H_0}N_q(U(t))\lesssim r$ and continuity of $m(z):=L^{-1}\int_0^L U(H_0,x)\,\mathrm dx$. For any unit row $\ell$ with $\ell DF(q)=\lambda\ell$, Taylor expansion shows $\TV_{\mathbb R}(\ell F(U)-\lambda\ell U)\lesssim r^2$. By \eqref{eq:5.5}, for bounded $I$ and $0\le t<t+h\le H_0$,
\[
 \int_I|\ell(U(t+h,x+\lambda h)-U(t,x))|\,\mathrm dx
 \le h\sup_{0\le\tau\le H_0}\TV_{\mathbb R}(\ell F(U(\tau))-\lambda\ell U(\tau))\lesssim hr^2 .
\]
Since $H_0|\lambda|>L+\eta$, backtracking lands in the constant exterior, so $|m(z)-z|\lesssim r^2$. For small $r$, Brouwer's fixed-point theorem applied to $z\mapsto z+q-m(z)$ on $\overline B_r(q)$ ensures $m(z)=q$.

To bound the terminal variation, refine the portions so that each carries both its origin and its weight. Crossings preserve signs. Distribute each output proportionally among incoming portions of its family, each growing by at most $e^{Cr}$ by \eqref{eq:6.4}. At mergers within a family, retain maximal portions of the outgoing sign and tag excess and transverse births. For their total birth strength $D$ through $H_0$, $d=\TV X$ and mergers $\gamma\in\mathcal C_{\mathrm{mer}}$ of sizes $A_\gamma,B_\gamma$, \eqref{eq:cubic} and \eqref{eq:6.4} imply
\[
 D\lesssim\sum_{\gamma\in\mathcal C_{\mathrm{mer}}} A_\gamma B_\gamma(A_\gamma+B_\gamma)\lesssim r^3.
\]

Now expand $A_\gamma B_\gamma$ over pairs of birth sizes $\alpha_\pi,\beta_\pi$. Survivors stay together, so pairs meet at most once. With $O(r)$ total births, tagged pairs contribute $O(r^2D)$. Initial pairs meeting by $H_0$ satisfy $|x_1(0)-x_2(0)|\le H_0\operatorname{diam}B_i<\eta$. Exterior fans stay ordered, so these pairs come from interior data of total strength $O(d)$. For these $\pi\in\mathcal I_0$ with merging sizes $A_\pi,B_\pi$,
\[
 \sum_{\pi\in\mathcal I_0}\alpha_\pi \beta_\pi (A_\pi+B_\pi)\lesssim(d+D)\sum_{\pi\in\mathcal I_0}\alpha_\pi \beta_\pi \lesssim d^2(d+D),
 \qquad D\le C[(r^2+d^2)D+d^3].
\]
If $C(r^2+d^2)\le1/2$, then $D\le2Cd^3$. At time $H_0$, all untagged initial portions have exited $(0,L)$, leaving only tagged waves and $O(\nu)$ auxiliaries. Passing to the limit with lower semicontinuity and $m(z)=q$ gives $N_q(U(H_0))\lesssim d^3$. Increasing staircases along one rarefaction curve remain ordered and produce no mergers or tags. \hfill$\square$

\smallskip\noindent\emph{Proof of sufficiency in Theorem~2.1 and Corollary~2.4.} \textit{Case 1. A straight segment.}
On a straight first-family arc through $P$ the law is scalar. For $N_P(X)\le\varepsilon$, extend $X$ by $P$ on $x<0$ and by its trace on $x>L$. After shifting the boundary slightly left to avoid interaction vertices, only first-family waves enter $x<ct$, and both Riemann solvers preserve the straight arc, so
\[
 U(H_0,\cdot)\in P+\mathbb Rr_1(P)\ \text{a.e.},\qquad U(2H_0)=\boldsymbol P ,
\]
where the second traversal feeds $P$ from $x=L$. Lemma~6.3 then steers $\boldsymbol P$ to $q$ in time $H_0$.

\textit{Case 2. Strict curvature.}
Fix a small $2$-shock $P\to R_*=\mathscr S_2(-a,P)$ where $K_2(P)<0$ \cite{chern,g1,gd}. For each nearby right trace $R$, the left states $A$ on its shock curve satisfy $0<\mathrm dw_1/\mathrm dw_2\asymp_{P,a}1$ by Lemma~6.1, so from $w_2(A)=w_2(P)$ we reach each successive curve by raising at most one coordinate. For $N_{R_*}(X)\le\varepsilon$, track waves ahead of the $2$-shock. Auxiliaries outrun it and physical portions cross at most once by Lax admissibility. Thus \eqref{eq:6.4} bounds the time variation of $R(t)$ and hence of $A(t)$:
\begin{equation}\label{eq:7.3}
 |R(0)-R_*|+\TV_t R\lesssim\varepsilon,\qquad |A(0)-P|+\TV_t A\lesssim_{P,a}|R(0)-R_*|+\TV_t R .
\end{equation}

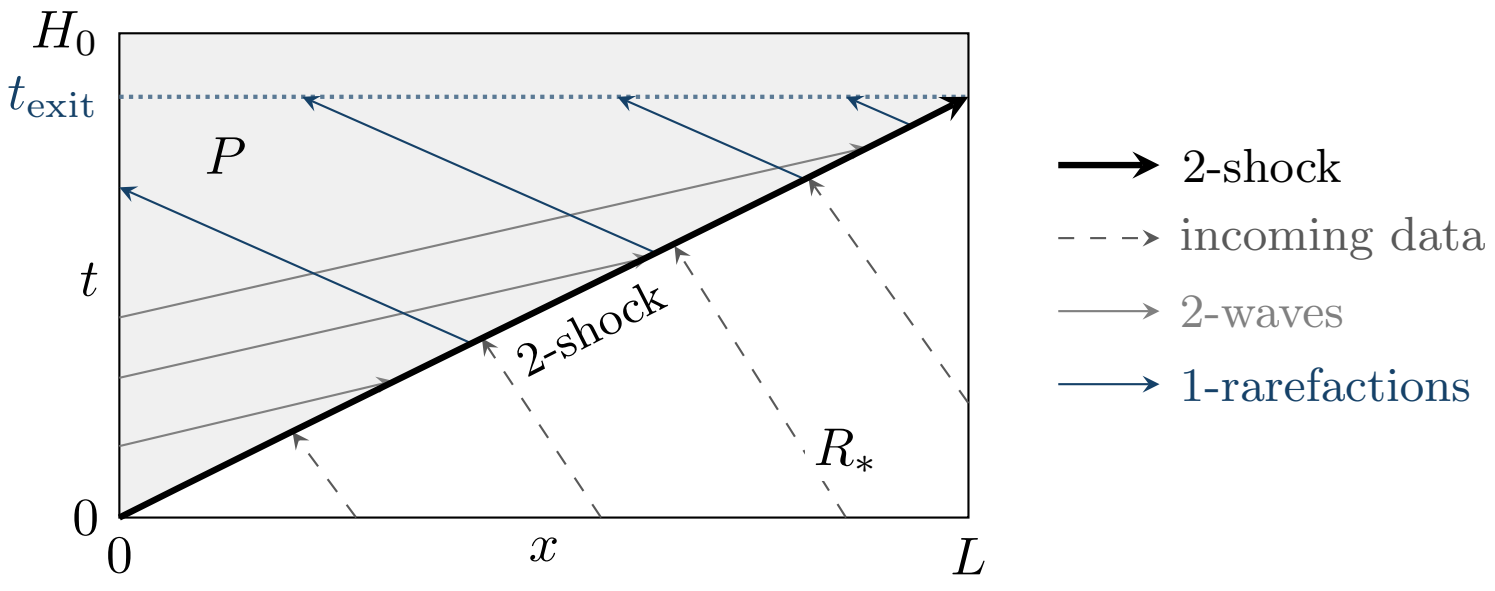
\begin{figure}[htbp]
\centering
\begin{tikzpicture}[font=\small,>=stealth,x=1.08cm,y=1.05cm]
\fill[black!6] (0,0) .. controls (1.9,0.98) and (3.5,1.76) .. (5.2,2.65) -- (5.2,3.05) -- (0,3.05) -- cycle;
\draw (0,0) rectangle (5.2,3.05);
\draw[navy!70,densely dotted,thick] (0,2.65) -- (5.2,2.65);
\draw[dashed,black!65,->] (1.45,0) -- (1.06,0.54);
\draw[dashed,black!65,->] (2.95,0) -- (2.22,1.13);
\draw[dashed,black!65,->] (4.45,0) -- (3.40,1.71);
\draw[dashed,black!65,->] (5.2,0.72) -- (4.22,2.14);
\draw[black!50,->] (0,0.45) -- (1.68,0.86);
\draw[black!50,->] (0,0.88) -- (3.25,1.64);
\draw[black!50,->] (0,1.26) -- (4.58,2.33);
\draw[navy,->] (2.15,1.10) -- (0,2.08);
\draw[navy,->] (3.30,1.66) -- (1.12,2.65);
\draw[navy,->] (4.20,2.13) -- (3.05,2.65);
\draw[navy,->] (4.85,2.47) -- (4.45,2.65);
\draw[very thick,->] (0,0) .. controls (1.9,0.98) and (3.5,1.76) .. (5.2,2.65);
\node[below] at (0,0) {$0$};
\node[below] at (5.2,0) {$L$};
\node[below] at (2.6,0) {$x$};
\node[left] at (0,0) {$0$};
\node[left,navy] at (0,2.65) {$t_{\mathrm{exit}}$};
\node[left] at (0,3.05) {$H_0$};
\node[left] at (0,1.50) {$t$};
\node[fill=black!6,inner sep=1.5pt] at (0.65,2.28) {$P$};
\node[fill=white,inner sep=1.5pt] at (4.45,0.42) {$R_*$};
\node[rotate=27,below,fill=white,inner sep=1pt,font=\footnotesize] at (2.82,1.33) {$2$-shock};
\begin{scope}[shift={(5.75,2.22)}]
\draw[very thick,->] (0,0) -- (0.62,0) node[right,font=\footnotesize] {$2$-shock};
\draw[dashed,black!65,->] (0,-0.46) -- (0.62,-0.46) node[right,font=\footnotesize] {incoming data};
\draw[black!50,->] (0,-0.92) -- (0.62,-0.92) node[right,font=\footnotesize] {$2$-waves};
\draw[navy,->] (0,-1.38) -- (0.62,-1.38) node[right,font=\footnotesize] {$1$-rarefactions};
\end{scope}
\end{tikzpicture}
\caption{Case~2 of Theorem~2.1 (arrows point forward in time). A $2$-shock of speed $s$ sweeps $(0,L)$ by $t_{\mathrm{exit}}\le H_0$, absorbing the incoming data in the right patch $R_*$. Behind it in the left patch $P$, faster $2$-waves ($\lambda_2>s$) enter at $x=0$ and hit the shock, while slower $1$-rarefactions ($\lambda_1<0$) travel to the left across $t=t_{\mathrm{exit}}$.}
\label{fig:sweep}
\end{figure}

Choose neighborhoods of $P,R_*$ with uniform Lax speed gaps so that for small $\varepsilon$ the shock exits $(0,L)$ by time $H_0$. Construct the waves from the shock curve in decreasing $x$ and reverse impact order, splitting increments at scale $\nu$ with speed $-1/\lambda_i$ at each final state. All steps stay behind the shock since $\lambda_1<0<s<\lambda_2$ in the left patch implies
\[
 \frac{\mathrm dt}{\mathrm d(-x)}=-\frac1{\lambda_i}>-\frac1s
 \qquad\text{for every state in the left patch and every nearby shock speed }s.
\]
Genuine nonlinearity separates successive steps of the same family, while distinct families commute and cross at most once. Both invariants are nondecreasing in time, with only $w_2$ reversing in space, so \eqref{eq:7.3} bounds the budget. At exit only increasing $1$-rarefactions remain (Figure~\ref{fig:sweep}). Lemma~6.3 steers to $q$.

\textit{Preparation and arrival.} Replace $X$ by its cell means $X^\nu$. Compressive steps cost $O(\nu|v-u|)$ by arc integration, so \eqref{eq:prop51} and \eqref{eq:4.3} imply
\[
 \sup_t N_p(U(t))\lesssim |P-p|+a+C_{P,a}\varepsilon,\qquad
 e\le\|X^\nu-X\|_1+CH_0 b\nu\to0 .
\]
On straight arcs omit $a$ and use uniform constants. Choose $P$, then $a$ if needed, then $\varepsilon$ for budget $b/\kappa(p)$. Take $\delta\le\varepsilon$ with $C\delta^3<\varepsilon$ for the cubic bound in Lemma~6.3. Lemma~6.3 produces mean $P$ or $R_*$ in Cases~1 and~2 respectively. If that target mean is $p$, which holds with $P=\mathscr S_2(a,p)$ when $K_2(p)<0$, no preliminary traversal is needed. By \eqref{eq:5.7}, Cases~1 and~2 take at most $4H_0$ and $3H_0$, respectively. Spatial reflection interchanges the two families. Thus \eqref{eq:bottom} implies $\ell^C(b),\ell^0(b)\ge\min\{\delta/b,1/(1+4H_0)\}$. \hfill$\square$

\section{Planar necessity by dense shock regeneration}

Assume nonnegative curvatures ($K_i\ge0$, i.e., $C^j_{ii}\le0$) and no straight arcs near $p$. We adapt the density argument of \cite{bc} using Lemma~6.2. For positive wave decay see \cite{by}.

\subsection{An estimate on every interval}

In this section write $\partial_i=\partial_{w_i}$, $r_i=\partial_i U$ for the inverse coordinate map, and $g_i=\partial_i\lambda_i$. In the Riemann fan from $u$ to $v$, $A_i(u,v)$ denotes the drop $w_i(u_-)-w_i(u_+)$ across wave $i$ with left and right states $u_-,u_+$, taken as zero if absent. It is negative for expansions and positive for shocks, whose size we measure by this drop. For small BV profiles on bounded intervals $J$ and $B\ge0$ consider
\begin{equation}\label{eq:8.1}
 A_i(U(l+),U(r-))\ge-B(r-l),\qquad (l,r)\subset J,\quad i=1,2.
\end{equation}
Let $\mathcal P$ consist of small BV line profiles with constant tails and finitely many jumps resolved solely by shocks, Lipschitz between jumps with $\theta_i=\partial_x w_i\ge0$.

\smallskip\noindent \textbf{Lemma 7.1.}
\textit{For $U\in\mathcal P$, set $V_i=\sum_{x\in J_U\cap(l,r)}(A_i(U(x-),U(x+)))_+$. For $j\ne i$,}
\begin{equation}\label{eq:8.2}
 A_i(U(l+),U(r-))\ge (1-C_*V_j)V_i-C\int_l^r(\theta_1+\theta_2)\,\mathrm dx.
\end{equation}
\textit{Two $j$-shocks of size $\ge d>0$ add a uniform $m(d)>0$. Up to fixed constant factors in the slope bound $B$, \eqref{eq:8.1} characterizes $L^1(J)$ limits from $\mathcal P$ with $\theta_i\le B$ and uniformly small TV. Under these bounds, marked $i$-shocks of size $\ge d$ retain size $\ge d/2$ at interior limit points. Finitely many jump traces can be preserved.}

\smallskip\noindent\emph{Proof.}
By reflection consider $A_2$. Write $w_2=\phi(w_1)$ for the $1$-wave curve from $u$, and let $m_1$ be the first coordinate of the intermediate state $(m_1,\phi(m_1))$. By Lemma~6.1, $\phi$ is nonincreasing and $0\le v_1-m_1=O(A_2^2)$. Thus $\phi(v_1)\le\phi(m_1)$ and
\[
 A_2(u,v)\ge\phi(v_1)-v_2=(1+o(1))A_2(u,v),\qquad
 |\phi'(v_1)|\lesssim V_1^2\quad(v_1\ge u_1-V_1).
\]
Retaining only the $1$-shocks of $U$ on $(l,r)$, both $A_2$ and $\phi(v_1)-v_2$ vanish if there is at most one $1$-shock, and exceed $m(d)>0$ uniformly if at least two $1$-shocks have size $\ge d$ (Lemma~6.2). Now restore all $2$-shocks and continuous increments in spatial order: by \eqref{eq:7.2}, propagating a perturbation across subsequent $1$-shocks has Jacobian $I+O(V_1)$, so each $2$-shock of size $a$ raises $\phi(v_1)-v_2$ by $\ge(1-C_*V_1)a$, while $\theta_1,\theta_2\ge0$ lower it by at most $C(\theta_1+\theta_2)\,\mathrm dx$, proving \eqref{eq:8.2}.

For $U\in\mathcal P$ with $\theta_i\le B$ and $C_*V_j\le1/2$, \eqref{eq:8.2} gives $A_i\ge V_i/2-2CB(r-l)$, so \eqref{eq:8.1} passes to $L^1(J)$ limits with $2CB$ in place of $B$. At any interior limit point $x_*$ of marked $i$-shocks of size $\ge d$, extract a subsequence converging a.e. with the marks tending to $x_*$. Passing to limits at continuity points $l<x_*<r$ of $U$ where the subsequence converges and shrinking $(l,r)\downarrow\{x_*\}$ yields $A_i(U(x_*-),U(x_*+))\ge d/2$.

Conversely, given $U$ satisfying \eqref{eq:8.1} and finitely many marked jumps, fit a mesh of maximum step $h$ to the marks. On each cell $(l,r)$, replace any fan expansion by linear interpolation in Riemann coordinates over the central subinterval of length $(r-l)/4$ in its assigned half, and extend $U_h$ by boundary traces:
\[
 0\le \theta_i\le 4B,\qquad \TV U_h\lesssim\TV U,\qquad
 \|U_h-U\|_{L^1(J)}\lesssim h\TV U .\tag*{$\square$}
\]

\subsection{Shock strength and characteristic separation}

\smallskip\noindent \textbf{Proposition 7.2.}
\textit{Line evolution preserves $\mathcal P$. For $t>0$ on continuous pieces, a.e. in space,}
\begin{equation}\label{eq:8.3}
 0\le \theta_i(t,x)\lesssim\min\{t^{-1},\max_m\|\theta_m(0)\|_\infty\}.
\end{equation}
\textit{Once characteristics meet a shock of their family, follow it through collisions. For slopes bounded by $K$ on $[r,t]$, tracked shock size $a$ and separation $l=x_+-x_-$ within a family satisfy}
\begin{equation}\label{eq:8.4}
 a(t)\ge a(r)e^{-CK(t-r)-CV_0},\qquad
 \sup_{r\le s\le t}l(s)+a_*\,(t-r)\le Ce^{CK(t-r)}l(r).
\end{equation}
\textit{Here $V_0$ is initial variation. The second bound holds until meeting, with $a_*=0$, or with $0<a_*\le\inf_{r\le\tau<t}a(\tau)$ if one path carries a shock throughout $[r,t)$.}

\smallskip\noindent \emph{Proof.} \textit{Step 1. Choice of coordinates.}
In any dimension center state and flux at zero, and take a Lipschitz primitive $W$ with $W_x=U$, $W_t=-F(U)$ on the line or strip. For a constant row $\ell$, introduce the reciprocal coordinates \cite{af1,af2}
\begin{equation}\label{eq:8.5}
\begin{aligned}
 y&=x+\ell W,\qquad d=1+\ell U,\qquad g=\ell F(U),\\
 V&=W_y=U/d,\qquad G(V)=-\partial_t W|_y=F(U)-gV .
\end{aligned}
\end{equation}
Locally $3/4<d=y_x<5/4$, with inverse transformation defined by $-\ell$. Since $\mathrm dy=d\,\mathrm dx-g\,\mathrm dt$, the chain rule preserves both weak laws with comparable slice norms. Continuity of $W$ and BV compactness imply local $L^1$ continuity of $V=W_y$. At a shock, $[g]=s[d]$ by Rankine--Hugoniot, so $s^\prime=d_\pm s-g_\pm$ is single-valued. Since $D_Ug\,r_j=\lambda_j\ell r_j$,
\begin{equation}\label{eq:8.6}
 \lambda'_i=d\lambda_i-g,\qquad
 D_U\lambda'_i r_j=dD\lambda_i r_j+(\lambda_i-\lambda_j)\ell r_j .
\end{equation}
Lax gaps scale by trace factors and $DV\,r_i$ retains GN/LD type. In the plane, fix $0<2k<\min_i g_i(0)$. Setting $D_U\lambda'_1 r_2(0)=D_U\lambda'_2 r_1(0)=-k/2$ uniquely determines $\ell$.

\smallskip\noindent\textit{Step 2. Evolution between collisions.}
Suppress primes, write $x$ for $y$, and divide slopes by $d$. Locally $0<-\partial_j\lambda_i<k<g_i/2$ for $j\ne i$. Freezing characteristic and shock speeds for time $h$ with slopes in $[0,B]$ and $0<kBh<1$, for $\Delta x>0$ on a continuous piece we have
\begin{equation}\label{eq:8.7}
 \Delta(x+h\lambda_i)=\Delta x+h\bigl(g_i\Delta w_i+(\partial_j\lambda_i)\Delta w_j\bigr)
 \ge (1-kBh)\Delta x+2kh\Delta w_i
 \ge (B^{-1}+kh)\Delta w_i,
\end{equation}
with derivatives averaged along the segment in $w$-coordinates. Flat pieces stay flat if $B=0$.

At a $j$-shock of size $a$, use $L,R$ for traces and $\mathrm{in},\mathrm{out}$ for the incoming and outgoing sides for family $i$. Truncate both $j$-graphs and the incoming $i$-graph, apply the jump law to their updated traces, and interpolate the $w_i$-gap linearly. By \eqref{eq:8.7}, each incoming trace increment $\Delta w_m$ over the step satisfies $(s-\lambda_m)\Delta w_m\ge0$ and has modulus $\le h|s-\lambda_m|B/(1+kBh)$, with both Lax gaps $|s-\lambda_j^{L,R}|=O(a)$. By \eqref{eq:7.2}, inverted when $j=2$, all three contributions to the outgoing increment have the same sign, so
\[
 |\Delta w_i^{\mathrm{out}}|\le(1+o(a))|\Delta w_i^{\mathrm{in}}|+Ca^2(|\Delta w_j^L|+|\Delta w_j^R|).
\]
On the interpolation strip of width $h|s-\lambda_i^{\mathrm{out}}|$,
\[
 0\le\theta_i\le\frac B{1+kBh}
 \frac{(1+o(a))|s-\lambda_i^{\mathrm{in}}|+Ca^3}
 {|s-\lambda_i^{\mathrm{out}}|}\le\frac B{1+kBh}.
\]
Transverse characteristics enter from the right for $j=2$, the left for $j=1$. From left to right $w_j$ drops by $a$ and $w_i$ rises. Since $-\partial_j\lambda_i\ge k/4$ locally and $\partial_i\lambda_i>0$, the outgoing gap exceeds the incoming gap by at least $ka/4$. Thus for small $a$,
\[
 (1+o(a))|s-\lambda_i^{\mathrm{in}}|+Ca^3
 \le |s-\lambda_i^{\mathrm{in}}|+ka/4
 \le |s-\lambda_i^{\mathrm{out}}|.
\]

Separate coincident shocks initially by $\varepsilon>2Mh$ with $\varepsilon\to0$, after which they diverge. Partial steps provide Lipschitz bounds for the approximation $V_h$ up to shocks, with speed errors $O(hB)$. In transformed coordinates, outside interpolation strips and at shocks respectively,
\[
 |(V_h)_t+DG(V_h)(V_h)_y|\lesssim hB^2,\qquad
 |[G(V_h)]-s[V_h]|\lesssim hB .
\]
On a partial step of length $\tau$, graph inversion gives Lipschitz endpoint values. Across the strip of width $\asymp\tau$,
\[
 |\Delta w_i|\lesssim B\tau,\qquad |\partial_t w_i|\lesssim B+|\Delta w_i|/\tau .
\]
For a fixed number of shocks, a uniformly bounded residual on strips of total area $O(h)$ gives a weak solution with Lax shocks by compactness. Monotonicity and trace continuity keep variation small locally. Proposition~4.1(ii) identifies the limit with $S_t$. Iterating $B\mapsto B/(1+kBh)$ proves \eqref{eq:8.3} in the original coordinates.

\smallskip\noindent\textit{Step 3. A common weight.}
For family $i$ use \eqref{eq:8.5} on the original solution with $C_*$ from \eqref{eq:8.2} and
\[
 \ell=H\operatorname{sgn}(\lambda_i(0))D(w_1+w_2)(0),\qquad
 H>4C_*+\max_{i\ne j}\frac{|\partial_j\lambda_i(0)|}{\lambda_2(0)-\lambda_1(0)},\qquad 1/2\le d\le2.
\]
Use the left trace on $1$-shocks and the right trace on $2$-shocks, with superscripts $-,+$ denoting values before and after impact. Across the intervening transverse shocks of total size $V_j$, \eqref{eq:7.2} and the crossing direction imply $d^+-d^-\le-HV_j/2$. Thus $d^-\le2$ and \eqref{eq:8.2} imply
\begin{equation}\label{eq:8.10}
 \frac{d^+}{d^-}\le 1-\frac{HV_j}{4}\le 1-C_*V_j\le\frac{a^+}{a^-} .
\end{equation}
Between collisions, integrating along parallel offsets bounds coordinate rates on the shock by $K|s-\lambda_k|$. Since its Lax gaps are $O(a)$, $\tfrac{\mathrm d}{\mathrm dt}\log(a/d)\ge-CK$ and \eqref{eq:8.10} ensures $\log(a/d)$ never jumps down. Integrating with $\operatorname{osc}d\lesssim V_0$ (Proposition~4.1) proves the first bound in \eqref{eq:8.4}.

With $H$ chosen above, \eqref{eq:8.6} implies $D_U\lambda_i^\prime r_j>0$ for $j=1,2$ since $\operatorname{sgn}(\lambda_i)(\lambda_i-\lambda_j)>0$ for $j\ne i$. Thus $\lambda_i^\prime$ has slope $\le CK$ on continuous pieces and drops across shocks by \eqref{eq:7.2} since transverse rises are cubic. At a carried shock of size $\ge a_*$ its Lax gap from $s^\prime$ is $\ge c_*a_*$. Hence for $\tilde l(\tau)=y_+(\tau)-y_-(\tau)$,
\[
 \dot{\tilde l}+c_*a_*\le CK\tilde l
 \quad\Longrightarrow\quad
 \tilde l(\tau)+c_*a_*(\tau-r)\le e^{CK(\tau-r)}\tilde l(r),
\]
hence the second bound in \eqref{eq:8.4}.

\smallskip\noindent\textit{Step 4. Continuation.}
By \eqref{eq:8.2} collisions produce only shocks without increasing their count. At restarts $\TV U\lesssim V_0$ by fan inversion and Proposition~4.1. Before an accumulation time the count stabilizes, so collisions are binary with outgoing order $1,2$. Take a maximal block of consecutive ranks in which each adjacent pair meets infinitely often. Bounded speeds force a common limiting position. Yet after the last exterior collision the extreme ranks move apart once each has collided, a contradiction. \hfill$\square$

For $U(t)=S_tX$ with small line data $X$, spread expansions as in Lemma~7.1 and use $L^1$ stability and \eqref{eq:8.3} to obtain
\begin{equation}\label{eq:8.12}
 A_i(U(t,l+),U(t,r-))\ge -C(r-l)/t,\qquad t>0,\quad l<r .
\end{equation}

\subsection{Propagation of dense shocks}

Fix $0<c<\min_i|\lambda_i|$ locally. At each wave collision, we also restart the approximation with the outgoing Riemann fans.

\smallskip\noindent \textbf{Proposition 7.3.}
\textit{Allow continuous moving endpoints, imposing the process conditions on the resulting strip with a uniform slice budget and local $L^1$ time continuity.
Let $\gamma$ be an interior path with $\operatorname{Lip}\gamma<c$.
Assume initially, near $\gamma(0)$, \eqref{eq:8.1} for finite $B$
and dense shocks of one family.
Then both families have dense shocks near $\gamma(t)$ at every positive time.}

\smallskip\noindent \emph{Proof.}
For line data satisfying \eqref{eq:8.1}, let $J_i(t)$ be the set of jump points carrying an $i$-shock. We claim that for $0<2Mh<b-a$,
\[
 [a,b]\subset\overline{J_1(0)}
 \quad\Longrightarrow\quad [a-ch,b-Mh]\subset\overline{J_1(h)}\cap\overline{J_2(h)} .
\]
For $1$-shocks, finite nets of marked shocks persist by \eqref{eq:8.3}--\eqref{eq:8.4} with mesh growth $l(t)\le Ce^{CKt}l(0)$ for $K$ independent of the approximating mesh, so speed bounds, $L^1$ stability, and Lemma~7.1 give $[a-ch,b-Mh]\subset\overline{J_1(h)}$.

For any interval $J\Subset(a-ch,b-Mh)$ restart at $0<t_0<h$ with $M(h-t_0)<|J|/4$ using \eqref{eq:8.12}. Mark a $1$-shock in the middle half of $J$. With slope bound $K$ from Lemma~7.1, \eqref{eq:8.4} supplies a lower bound $a_*>0$ uniform under refinement and forces merger before $h$ if we mark a second such shock so close that $Ce^{CK(h-t_0)}l(t_0)<a_*(h-t_0)$, where $C$ is the constant in \eqref{eq:8.4}. Both marks persist under refinement with a common lower bound $d>0$. Lemma~7.1 produces a $2$-shock of size $\ge m(d)$ which persists to $h$ by \eqref{eq:8.4}. Reflecting from arbitrarily early positive times establishes both families on $[a+Mh,b+ch]$ as well. Since $a+Mh<b-Mh$, the union covers $[a-ch,b+ch]$.

\begin{figure}[htbp]
\centering
\begin{tikzpicture}[font=\small,>=stealth,x=1.08cm,y=1.05cm]
\fill[black!6] (2.1,0) -- (6.3,0) -- (4.9,2.1) -- (1.1,2.1) -- cycle;
\fill[navy!9] (2.1,0) -- (6.3,0) -- (7.3,2.1) -- (3.5,2.1) -- cycle;
\fill[navy!17] (2.1,0) -- (6.3,0) -- (4.9,2.1) -- (3.5,2.1) -- cycle;
\draw[black!35] (0.4,0) -- (8.0,0);
\draw[black!35] (0.4,2.1) -- (8.0,2.1);
\draw[thick] (2.1,0) -- (1.1,2.1);
\draw[dashed,black!70] (6.3,0) -- (4.9,2.1);
\draw[dashed,navy!75] (2.1,0) -- (3.5,2.1);
\draw[thick,navy] (6.3,0) -- (7.3,2.1);
\draw[very thick] (2.1,0) -- (6.3,0);
\draw[very thick,navy] (1.1,2.1) -- (7.3,2.1);
\foreach \x in {1.1,3.5,4.9,7.3} \draw (\x,2.02) -- (\x,2.18);
\foreach \x in {2.1,6.3} \draw (\x,-0.08) -- (\x,0.08);
\draw[very thick,navy] (4.2,0) .. controls (4.05,0.75) and (4.45,1.35) .. (4.30,2.1);
\fill[navy] (4.2,0) circle (1.5pt) (4.30,2.1) circle (1.5pt);
\node[left] at (0.4,0) {$t=0$};
\node[left] at (0.4,2.1) {$t=h$};
\node[below] at (2.1,-0.06) {$a$};
\node[below] at (6.3,-0.06) {$b$};
\node[below,navy] at (4.2,-0.06) {$\gamma(0)$};
\node[above,font=\footnotesize] at (1.1,2.15) {$a-ch$};
\node[above,font=\footnotesize] at (3.5,2.15) {$a+Mh$};
\node[above,font=\footnotesize] at (4.9,2.15) {$b-Mh$};
\node[above,font=\footnotesize] at (7.3,2.15) {$b+ch$};
\node[font=\footnotesize,black!75] at (2.22,1.45) {$1$-cone};
\node[font=\footnotesize,navy] at (6.12,1.45) {$2$-cone};
\node[font=\footnotesize,black!65] at (3.42,0.52) {overlap};
\node[navy,right,font=\footnotesize] at (4.40,1.25) {$\gamma(t)$};
\end{tikzpicture}
\caption{One step of Proposition~7.3 with $2Mh<b-a$. Solid edges have speed $\pm c$ and dashed edges have speed $\pm M$. At $t=h$, the $1$-cone covers $[a-ch,b-Mh]$ and the reflected $2$-cone covers $[a+Mh,b+ch]$. Since $a+Mh<b-Mh$, the two cones overlap and cover $[a-ch,b+ch]$, outrunning $\gamma$ ($\operatorname{Lip}\gamma<c$).}
\label{fig:prop73}
\end{figure}
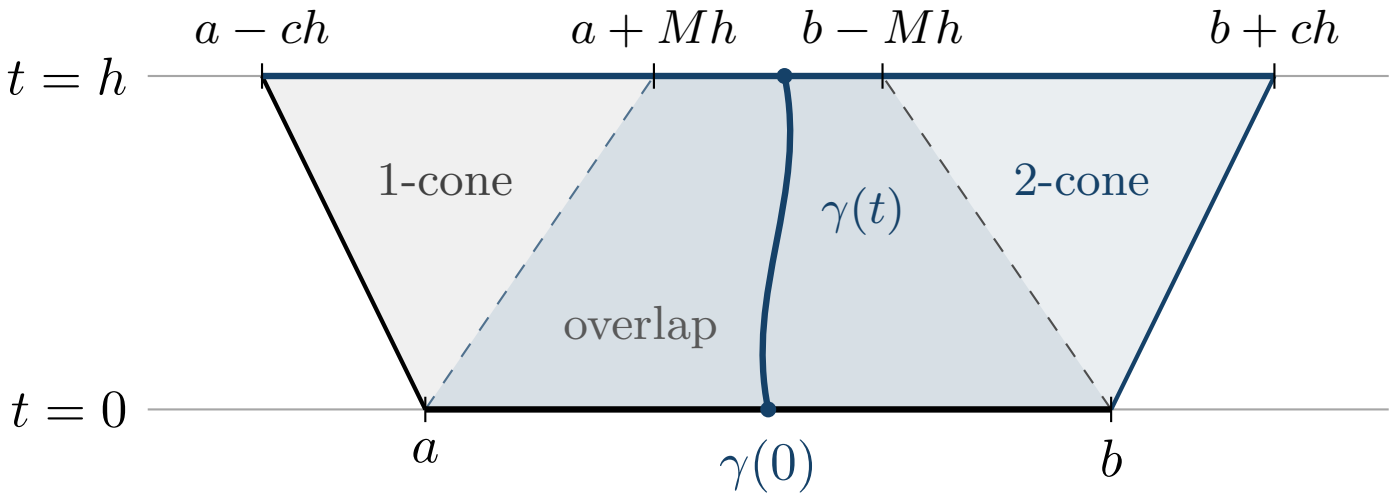

Along the path $\gamma$, letting $I(s)$ denote the spatial domain at time $s$, choose $r>Mh$ so that $[\gamma(t)-r-2Mh,\gamma(t)+r+2Mh]\subset I(s)$ for $t\le s\le t+h$, extend by boundary traces, and restart by \eqref{eq:5.2} and \eqref{eq:8.12}. For $[a,b]=[\gamma(t)-r,\gamma(t)+r]$, $|\gamma(t+h)-\gamma(t)|<ch$ implies $[\gamma(t+h)-r,\gamma(t+h)+r]\subset[a-ch,b+ch]$ at each step (Figure~\ref{fig:prop73}). \hfill$\square$

\smallskip\noindent\emph{Proof of necessity in Theorem~2.1 and Corollary~2.4.}
For distinct $x_k$ dense in $(0,L)$ and small $\sigma>0$, set
\begin{equation}\label{eq:dense}
 X_*(x)=p-\sigma\big(r_1(p)+r_2(p)\big)\sum_{x_k<x}2^{-k}.
\end{equation}
Both drops satisfy $D_2 A_i(p,p)[-r_1(p)-r_2(p)]=1$, so they are positive along every nontrivial forward increment. Hence \eqref{eq:8.1} holds with $B=0$ and both families have dense shocks. Applying Proposition~7.3 along constant paths rules out any constant interior interval at positive time, so Theorems~2.2--2.3 force the indicated bottom lengths to vanish. \hfill$\square$

\section{Tests of the classification}

\subsection{Linear quotients and invariant surfaces}

For $\lambda<0<\mu$ and smooth $H$ flat at zero, define a planar flux vanishing at zero by
\[
 U=(a-b^2/2,b+H'(a)),\qquad (F\circ U)_a=(\lambda+a)U_a,\quad (F\circ U)_b=(\mu+b)U_b .
\]
The cross derivatives $\partial_b\lambda_1,\partial_a\lambda_2$ vanish. From $U_a=(1,H^{\prime\prime}(a))$ and $U_b=(-b,1)$ the two curvature numerators are $H^{\prime\prime\prime}(a)$ and $1$. With the orientation of Theorem~2.1,
\[
 K_1=\frac{H'''(a)}{1+bH''(a)},\qquad K_2=\frac{1}{1+bH''(a)}>0.
\]
For $H=0$ the first family is straight. Inserting nonzero speeds between $\lambda_1(0)=\lambda<0<\mu=\lambda_n(0)$, set
\begin{equation}\label{eq:9.1}
 U=(a-b^2/2,(v_j)_{1<j<n},b+H'(a)),\qquad
 F_j=\lambda_j(0)v_j+v_j^2/2-(a-b)^2/2\quad(1<j<n).
\end{equation}
Lifting the middle fields one at a time via Proposition~2.5, which applies even when they are uncoupled, shows that $H'''(a)=\pm e^{-1/a^2}$ for $a\ne0$ gives opposite controllability outcomes with identical infinite jets at zero. We use conserved variables for weak solutions. Smooth solutions satisfy
\begin{equation}\label{eq:9.2} a_t+(\lambda+a)a_x=b_t+(\mu+b)b_x=0,\qquad
 (v_j)_t+(\lambda_j(0)+v_j)(v_j)_x=(a-b)(a_x-b_x).
\end{equation}
In these coordinates the eigenlines are independent of $H$. At zero the eigenframe is standard with $g_i(0)=1$, and differentiating $F_j$ gives $\partial^2_{11}F_j=\partial^2_{nn}F_j=-1$ and $\partial^2_{1n}F_j=1$, so \eqref{eq:6.1} implies
\[
 C^j_{11}=C^j_{nn}=-1,\qquad C^j_{1n}=1,\qquad \ell_j[r_n,r_1]\ne0 .
\]
\smallskip\noindent\emph{Absence of two-family shock-invariant surfaces.}
Parametrize such a surface locally by fan inversion. Successive shocks of family $j$ force $C^l_{jj}=0$ for every omitted $l$ by \eqref{eq:6.3}. Thus either extreme family forces all intermediate families. The fastest field projects to the second planar field, for which $K_2>0$. If $H'''$ is nonzero arbitrarily near zero then so is $K_1$ along the first integral curve, forcing both extremes.

\smallskip\noindent\emph{The linearized jump condition in dimension three.}
In dimension three, nonflat $H(a)=-a^3/6$ has $K_1(0)=-1<0$, so control holds by Theorem~2.1 and Proposition~2.5. Yet no right-going shock $B=\mathscr S_j(d,P)\to P$ ($d>0$) of speed $s$ admits a perturbation satisfying the linearized jump law and
\[
 \ell_k(B)\delta B>0,\qquad(\lambda_k(P)-s)\ell_k(P)\delta P\ge0\quad\text{for all }k .
\]
For a middle shock ($j=2$), $a$ is unchanged, so $\delta a(B)=\delta a(P)$ contradicts the signs for $k=1$ since $\lambda_1(P)<s$. For $j=3$, linearize $F(B)-F(P)=s(B-P)$ and apply a bounded row $z$ annihilating $B-P$ to eliminate $(\delta s)(B-P)$. Expanding the chord from both ends via \eqref{eq:shockexp}, with strength $d$ from $P$ and $-d$ from $B$, yields
\[
 z(DF(B)-sI)\delta B=z(DF(P)-sI)\delta P,\qquad
 zr_3(B)=-zr_3(P)+o(d)=\tfrac d2 zDr_3r_3(P)+o(d).
\]
Choosing $zr_2(P)=1$ and $zr_1(P)=\eta>0$ small makes
\[
 zDr_3r_3(P)=\frac{C^2_{33}}{\lambda_3-\lambda_2}+\eta\frac{C^1_{33}}{\lambda_3-\lambda_1}+O(d)<0
\]
by \eqref{eq:6.1} and $zr_3(P)=O(d)$. Thus $zr_3(B)<0$. By Lax ($\lambda_3(B)>s>\lambda_1(B),\lambda_2(B)$), the left side is strictly negative while the right side is nonnegative, a contradiction.

\subsection{The roles of speed and budget}

For Burgers' equation ($f(u)=u^2/2$) at $p=0$, extending data of size $\le\rho/16$ by $a=\rho/4$ on $x<0$ and by its right boundary trace on $x>L$ gives, by comparison with $a$ and its shock to $-\rho/16$ together with variation decay,
\[
 U(2L/(a-\rho/16))=\boldsymbol a,\qquad N_0(U(t))\le2a+\rho/16<\rho.
\]
Conversely, if $U$ vanishes on $I$ and $I_{Mh}\Subset(0,L)$, the Hopf--Lax envelope is flat there by \eqref{eq:5.2} and \cite{lax}. Each supporting parabola touches at its vertex, so the primitive one step earlier is constant on $I$. Iterating backward excludes $\mathsf K$. For the stationary law $u_t=0$, even $\mathsf C_0$ fails.

On $(0,1)$ take coordinate modes with distinct positive speeds, $p=0$, $e=(1,\dots,1)/\sqrt n$ and $X=aef$. For $f(0)=0$ and slopes alternating between $\pm1$ on $m$ equal cells, zero inflow implies
\[
 a=\rho/(1+1/m),\qquad N_0(U(t))\le a/m+a,\qquad \mathcal V(X)=a/m+\sqrt n\,a .
\]
Zero is reachable within $\rho$. If $b/\rho<\sqrt n$, Proposition~4.3 excludes \eqref{eq:3.13} for large $m$.

\smallskip\noindent\emph{Two unit eigenvectors.}
For linear transport with $1=\lambda_1<\lambda_2$ and $\kappa=\kappa(0)$, extending linearly upstream over length $h$ to $q$ and then constantly clears both modes by time $1+h$. If $N_0(X),|q|\le\delta$, then for orthogonal modes or constant data,
\begin{equation}\label{eq:ramp}
 \sup_{0\le t\le 1+h}N_0(U(t))\le\delta+\kappa\TV X+
 [1+(\kappa-1+|\ell_2|)\varepsilon](2\delta-\TV X),\qquad
 \varepsilon=(\lambda_2-1)(1+h)/h.
\end{equation}
The fraction of each unrestricted ramp outside the overlap is $\alpha=\min\{1,(\lambda_2-1)t/h\}\le\varepsilon$. By \eqref{eq:3.9} the variation is $\le(1-\alpha+\kappa\alpha)|q-X(0+)|$. Misalignment adds at most $|\ell_2|\varepsilon|q-X(0+)|$ to amplitude. For orthogonal modes, $|(\ell_1 X(x_1),\ell_2 X(x_2))|\le |X(x_1)|+|X(x_2)-X(x_1)|\le\|X\|_\infty+\TV X$.

\smallskip\noindent\emph{Orthogonal modes.}
Write $T_K^+,T_C^+$ for the times under \eqref{eq:3.13} at $b=\rho$. For coordinate modes with $\lambda_2=1+h^2$, $0<h\le1/10$, and $\delta=7\rho/25$,
\begin{equation}\label{eq:9.3}
 1\le T_K\le T_C\le1+h<2/\lambda_2=T_K^+=T_C^+ .
\end{equation}
The slow mode needs time $\ge1$. In \eqref{eq:ramp} the coefficient of $\TV X$ is $\sqrt2-1-\sqrt2\varepsilon>0$ since $\varepsilon\le11/100$. Thus $N_0(U(t))\le(2+1.11\sqrt2)\delta<\rho$ and $T_C\le1+h$. By Proposition~4.1(iii) jumps on a.e. slice involve one mode, so \eqref{eq:3.9} and \eqref{eq:3.12} charge modes separately under \eqref{eq:3.13}. For $e=(1,1)/\sqrt2$, opposite extremes $\pm\delta e$ coexist in the following range, so
\[
 \max(t,T-t)<1/\lambda_2\quad\Longrightarrow\quad
 \mathcal V(U(t))\ge\delta+g_0(2\delta e)=(1+2\sqrt2)\delta>\rho ,
\]
forcing $T_K^+\ge2/\lambda_2$. At $T=2/\lambda_2$ feed each mode zero until $T-1/\lambda_i$, then $q_i$. Since $T>1$, initial and final pieces are disjoint. The fast mode occurs only in the initial piece before $1/\lambda_2=T-1/\lambda_2$ and only in the final piece afterwards. Including jumps to zero, Cauchy--Schwarz bounds the coordinate variation by $\sqrt2\delta$ on the piece with the fast mode and $\delta$ on the other. Combined with the orthogonal amplitude estimate preceding this example, this shows that almost every slice satisfies
\[
 \|U(t)\|_\infty\le\delta,\qquad
 \TV U_1(t)+\TV U_2(t)\le(1+\sqrt2)\delta,\qquad
 \mathcal V(U(t))\le(2+\sqrt2)\delta<\rho.
\]

\smallskip\noindent\emph{Nearly parallel modes.}
Take unit modes with positive horizontal components and vertical components $\pm h$. By \eqref{eq:3.9}, $\kappa=1/h$ for small $h>0$. Taking $\lambda_2=1+h^3$ as $h\downarrow0$ with fixed $0<r=\delta/\rho<1/3$, for sufficiently small $\rho$ depending on $h$,
\begin{equation}\label{eq:9.4}
 T_K\to1,\qquad (2\kappa/\lambda_2)\log(1/(1-r))\le T_K^+\le2\kappa\log(1/(1-r))+O_r(1).
\end{equation}
Write $m_v$ for the vertical mean. As in \eqref{eq:logmargin}, $|m_v'|\le(\lambda_2/\kappa)(\rho-|m_v|)$ since a.e. slice charges modes separately by \eqref{eq:3.12} and the vertical components have modulus $1/\kappa$. For opposite vertical extremes the chain rule therefore implies
\[
 T\ge\frac{\kappa}{\lambda_2}\int_{-\delta}^{\delta}\frac{\mathrm ds}{\rho-|s|}
 =\frac{2\kappa}{\lambda_2}\log\frac1{1-r}.
\]
On a ramp from $a$ to $z$, the amplitude and variation estimates above imply
\[\begin{aligned}
 \|U(t)\|_\infty&\le\max\{|a|,|z|\}+|\ell_2|\varepsilon|z-a|,\\
 \mathcal V(U(t))-\|U(t)\|_\infty&=\sum_{i=1}^2\TV_{(0,1)}(\ell_i U(t))\le g_0(z-a)\le\kappa|z-a|.
\end{aligned}\]
Since $|\ell_2|\varepsilon\le1$ for small $h$, this shows $\mathcal V(U(t))\le\max\{|a|,|z|\}+(\kappa+1)|z-a|$. Thus the radial steps in the proof of Proposition~4.5 use $C_1=\kappa+1$, duration $1+h$ and $1/\log(1+1/C_1)=\kappa+O(1)$. Without \eqref{eq:3.13}, the direct ramp costs at most $(3+O(h))\delta<\rho$ by \eqref{eq:ramp}. The slow mode requires time one, so $1\le T_K\le1+h$.

\smallskip\noindent\emph{A nonstandard jump at equality.}
Take $F(u,v)=(u+u^2/2,2v+u^2/2)$, with first rarefaction curve $\gamma(u)=(u,u+\log(1-u))$. For the step $X$ from zero to $V=\gamma(a)$ with small $a>0$,
\[
 \mathcal V(X)=2|V|<|V|+\int_0^a|\gamma'(u)|\,\mathrm du
 =\min\{s:X\in Z\text{ for }b=\rho=s\}.
\]
Indeed, the signed arc length $\int_0^u|\gamma^\prime(s)|\,\mathrm ds$ is unchanged on vertical $2$-chords and decreases on $1$-shocks. Expansion $1$-chords $U_-\to U_+$ ($u_-<u_+$) have midpoint slope, so $\int_{u_-}^{u_+}|\gamma'(s)|\,\mathrm ds\le|U_+-U_-|+C(u_+-u_-)^2\le|U_+-U_-|+CP_1(U_-,U_+)$. Summing between samples approaching the traces in \eqref{eq:5.6} and adding amplitude $|V|$ proves the lower bound. Spread the arc over shrinking intervals and apply Proposition~4.3 and closedness for equality.

\section{The entire lower boundary in a scalar example}

For large-time transfer see L\'eautaud \cite[Cor.~1.6]{leautaud}. Take $p=0$, $f',f''>0$ on $[-b,b]$, $b=\rho$, $0<\delta\le b/3$, and $X_1=1$. Since every scalar pair is a chord with Lipschitz secant speed, Proposition~3.1 holds at any budget $b$ via unrestricted rounding.

\smallskip\noindent \textbf{Proposition 9.1.} \textit{For the two fixed-radius tests with prescribed targets, one has}
\begin{equation}\label{eq:10.1}\Gamma^C(\xi)=\Gamma^K(\xi)=\int^{\delta}_{-\delta}[L\xi-(1-\xi)f'(s)]_{+}\,\mathrm ds.
\end{equation}
\textit{The transfer $\delta\to-\delta$ is extremal throughout, and the bottom length is $f'(-\delta)/(L+f'(-\delta))$.}

\smallskip\noindent\emph{Proof.} \textit{Upper bound.} For $\xi>0$, set $t=(1-\xi)/\xi$. Extend cell means by the left target $q$ and right trace. On a mesh of maximal gap $\eta$ containing these values and $\pm\delta$, resolve descents by single shocks ($P=0$) and ascents by adjacent $\eta$-steps at secant speeds. Since $f''>0$, ascending fronts separate and collisions only remove fronts, so $\sum_j P_j(\tau)\le2\delta\eta\max f''$. By \eqref{eq:4.5},
\[
 \TV U\le2\delta,\qquad
 E_\alpha(X,\{q\})-\alpha t\le\|X-U(0)\|_1+t\sup_{0\le\tau\le t}\sum_jP_j(\tau)+\|U(t)-\boldsymbol q\|_1.
\]
Let $U^-,U^+$ be the Riemann solutions for the piecewise-linear $\eta$-mesh flux with left state $q$ and right states $-\delta,\delta$, respectively. Monotonicity gives $U^-\le\min\{U,q\}\le\max\{U,q\}\le U^+$. By Jensen's inequality for the convex map $a\mapsto(L-ta)_+$, any pair $u_-<u_+$ of secant speed $\sigma$ satisfies $(u_+-u_-)(L-t\sigma)_+\le\int_{u_-}^{u_+}(L-tf'(a))_+\,\mathrm da$. Applying this to the single downward shock of $U^-$ across $[-\delta,q]$ and to each ascending step of $U^+$ across $[q,\delta]$, we obtain
\[
 \|U(t)-\boldsymbol q\|_1
 \le\|U^+(t)-\boldsymbol q\|_1+\|U^-(t)-\boldsymbol q\|_1
 \le\int_{-\delta}^\delta(L-tf'(s))_+\,\mathrm ds.
\] Multiplying by $\xi=1/(1+t)$ and refining both meshes proves the upper bound in \eqref{eq:10.1}.

\textit{Lower bound.} For $-b\le q<\theta\le b$, set $v=\min(U,\theta)$ and $\alpha=f(\theta)-f(q)$. The tangent at $q$ bounds $f$ from below, so
\[
 0\le f(\theta)-f(v)\le\alpha+f'(q)(q-v)\qquad(v\le\theta).
\]
Set $I(\tau)=\int_{\min\{\tau f'(q),L\}}^L(q-v(\tau,x))\,\mathrm dx$. At the moving endpoint $x=\tau f'(q)<L$, the flux contribution is $f(\theta)-f(v)-f'(q)(q-v)\le\alpha$. Across interior chords, only expansions $u_-<\theta<u_+$ of secant speed $\sigma$ contribute positively to the bound on $I$, by $0\le\sigma(\theta-u_-)-[f(\theta)-f(u_-)]\le(u_+-u_-)[f'(u_+)-f'(u_-)]=P_1(u_-,u_+)$, while speed errors cost at most the residual. By \eqref{eq:4.4} and unit Lipschitz continuity, $I(t)-I(0)\le e+\alpha t$, while $I(0)=-L(\theta-q)$ for $X\ge\theta$ and $I(t)\ge0$ for $Y\le q$. Hence $e+\alpha t\ge L(\theta-q)$ and
\begin{equation}\label{eq:10.3} E_\alpha(X,Y)\ge L(\theta-q)\qquad(X\ge\theta,\ Y\le q).
\end{equation}
For $X=\boldsymbol\delta$, $q=-\delta$, use \eqref{eq:10.3} in \eqref{eq:4.6} with $\alpha=f(\theta)-f(-\delta)$ to get
\[
 \Gamma(\xi)\ge\sup_{-\delta\le\theta\le\delta}\bigl(\xi L(\theta+\delta)-(1-\xi)(f(\theta)-f(-\delta))\bigr)
 =\sup_{-\delta\le\theta\le\delta}\int_{-\delta}^\theta\bigl(L\xi-(1-\xi)f'(s)\bigr)\,\mathrm ds,
\]
which equals the right-hand side of \eqref{eq:10.1}. The case $\xi=0$ follows by continuity. \hfill$\square$

\subsection{Comparing finite levels}
Fix $0<c\le f'\le M$, $0<k\le f''\le B$, and $b=\rho$. Fix one closed alphabet $0\in\mathcal A\subset[-b,b]$ across all levels, drop both grids so that $D_N^\rho=0$, and in \eqref{eq:3.8} take admissible words of length $m$ at budget $s$ to be $\{w\in\mathcal A^m:R(w)\le s\}$ and targets $q\in\mathcal A\cap[-s,s]$. Set $R_N^\#(T)=(1+T)\Gamma_N^\#(1/(1+T))$ for $\#\in\{C,K\}$. Then
\begin{equation}\label{eq:10.4} R_m^K(jT)\le R_N^K(T)\le R_m^K(T)
 \qquad(j=\lceil N/m\rceil,\ 1\le m\le N,\ T\ge0).
\end{equation}
Indeed, uniform averaging over positive multiplicities in \eqref{eq:4.12} preserves constants, Lipschitz bounds, and heights, so $R_N^K(T)\le R_m^K(T)$. For the lower bound, let $\widehat A$ average a level-$m$ test $A$ over $j$ disjoint blocks of length $m$. Block distances average to $d_{jm}$. Each face difference acts on one block. For $w^{[a]}=(w_{am+1},\ldots,w_{(a+1)m+1})$, each edge occurs once in \eqref{eq:3.4}, so
\[ H_w^{jm}\cdot\widehat A-P(w)=\sum_{a=0}^{j-1}\bigl(H^m_{w^{[a]}}\cdot A-P(w^{[a]})\bigr)\le j\beta_m(A).\]
Thus $\beta_{jm}(\widehat A)\le j\beta_m(A)$ and $R_m^K(jT)\le R_{jm}^K(T)\le R_N^K(T)$.

\smallskip\noindent \textbf{Proposition 9.2.} \textit{For the full interval of admissible letters $[-b,b]$, $R_N^C(T)\ge R_N^K(T)>0$ at every level ($T\ge0$). For small $b$,}
\begin{equation}\label{eq:10.5}\frac{4kL^2\delta^2}{TNM^2}\le R_N^K(T)\lesssim_{c,B}\frac{L^2\delta^2}{TN}\qquad(T\ge2L/c).
\end{equation}

\smallskip\noindent \emph{Proof.} \textit{Lower bound.} Take $A(u)=-(\theta L/N)\sum_{j=1}^N u_j$ ($0\le\theta\le1$). On each ascending edge $\Delta=w_{j+1}-w_j>0$ with secant speed $s\le M$, the bound $f'(w_{j+1})-f'(w_j)\ge k\Delta$ implies
\[
 \theta s\Delta-P_1(w_j,w_{j+1})\le\theta M\Delta-k\Delta^2\le\frac{\theta^2 M^2}{4k},
\]
while descending edges contribute at most $0$, so $\beta_N(A)\le N\theta^2 M^2/(4k)$. For $u=(\delta,\ldots,\delta)$ and $q=-\delta$,
\[
 R_N^K(T)\ge2L\delta\theta-NT\theta^2 M^2/(4k).
\]
This is positive for small $\theta>0$. For $T\ge2L/c$ and small $b$, the maximizer satisfies $0<\theta=4kL\delta/(TNM^2)\le2kc\delta/(NM^2)\le1$, proving the lower bound in \eqref{eq:10.5}.

\textit{Upper bound.} Move from the target word $q^N$ to the constant input in $n_T=\lfloor Tc/(2L)\rfloor$ equal stages within budget $3\delta$. On ascents append successive mesh values ($N$ steps of size $d\le2\delta/(n_TN)$), then repeat the destination. On descents append the destination directly.

Append a letter to $u$ to form $w$, stopping if $w$ is constant. Otherwise draw uniformly on $[0,s)$, where $s$ is the secant speed between the last two maximal constant blocks, and delete a letter from the first maximal block with outgoing speed above the draw to obtain $u'$. Speeds increase on ascents and descents have two blocks. The last block survives: at most $N$ updates introduce the new mesh values, and each subsequent repetition removes a letter outside the final block, so at most $2N$ updates suffice. By \eqref{eq:3.4} and \eqref{eq:3.6}, the sum telescopes to $H_w\cdot A=(Ns/L)(A(u)-\mathbb E[A(u')\mid w])\le\beta_N(A)+P(w)$. As $s\ge c$,
\begin{equation}\label{eq:10.6}
 A(u)-\mathbb E[A(u')\mid w]\le L(\beta_N(A)+P(w))/(Nc).
\end{equation}
On an ascent fix two mesh points $r$ steps apart. Let $E_r$ denote their adjacency at some point in this stage, and let $J$ count draws falling between their $f'$-values until only the destination remains. By convexity, $E_r\subset\{J\ge r-1\}$. The conditional probability per draw is $\le Brd/c$, so for $2NBd/c\le4B\delta/c\le\log2-1/2$,
\[
 \Pr(E_r)\le\Pr(J\ge r-1)\le 2^{1-r}\mathbb E[2^J]\le2^{1-r}(1+Brd/c)^{2N}\le2e^{-r/2}.
\]
At each update on an ascent, each of the $N+1-r$ mesh pairs at separation $r$ contributes height at most $B(rd)^2$ if adjacent, so
\[
 \mathbb E P(w)\le 2Bd^2\sum_{r=1}^N(N+1-r)r^2e^{-r/2}\lesssim BNd^2,
\]
while $P(w)=0$ on descents. Since $2Nn_TL/(Nc)\le T$, summing \eqref{eq:10.6} in expectation over all updates costs $\le T\beta_N(A)+O(BTNd^2)$. As $n_T\ge Tc/(4L)$, $TNd^2\le64L^2\delta^2/(Tc^2N)$, proving \eqref{eq:10.5}. \hfill$\square$

\smallskip\noindent\emph{A quadratic flux.}
With $f(u)=4u+u^2/2$, $L=\delta=1$, and $b=\rho=3$, integrating \eqref{eq:10.1} yields
\begin{equation}\label{eq:10.7} \Gamma(\xi)=\frac{(4\xi-3)_+^2-(6\xi-5)_+^2}{2(1-\xi)}\quad(0\le\xi<1),\qquad\Gamma(1)=2.
\end{equation}
On the grids of Section~2.1 take $u=(h,\ldots,h)$, $q=-h$, $h=3/(N+1)^5<1$. For the linear test in the lower bound of Proposition~9.2, $\beta_N=0$ at $\theta=h/7$ since $s\le7$ and ascents have $\Delta\ge h$. Thus $\Gamma_N^C(\xi)\ge\Gamma_N^K(\xi)\ge2\xi h^2/7$ and both bottom lengths vanish.

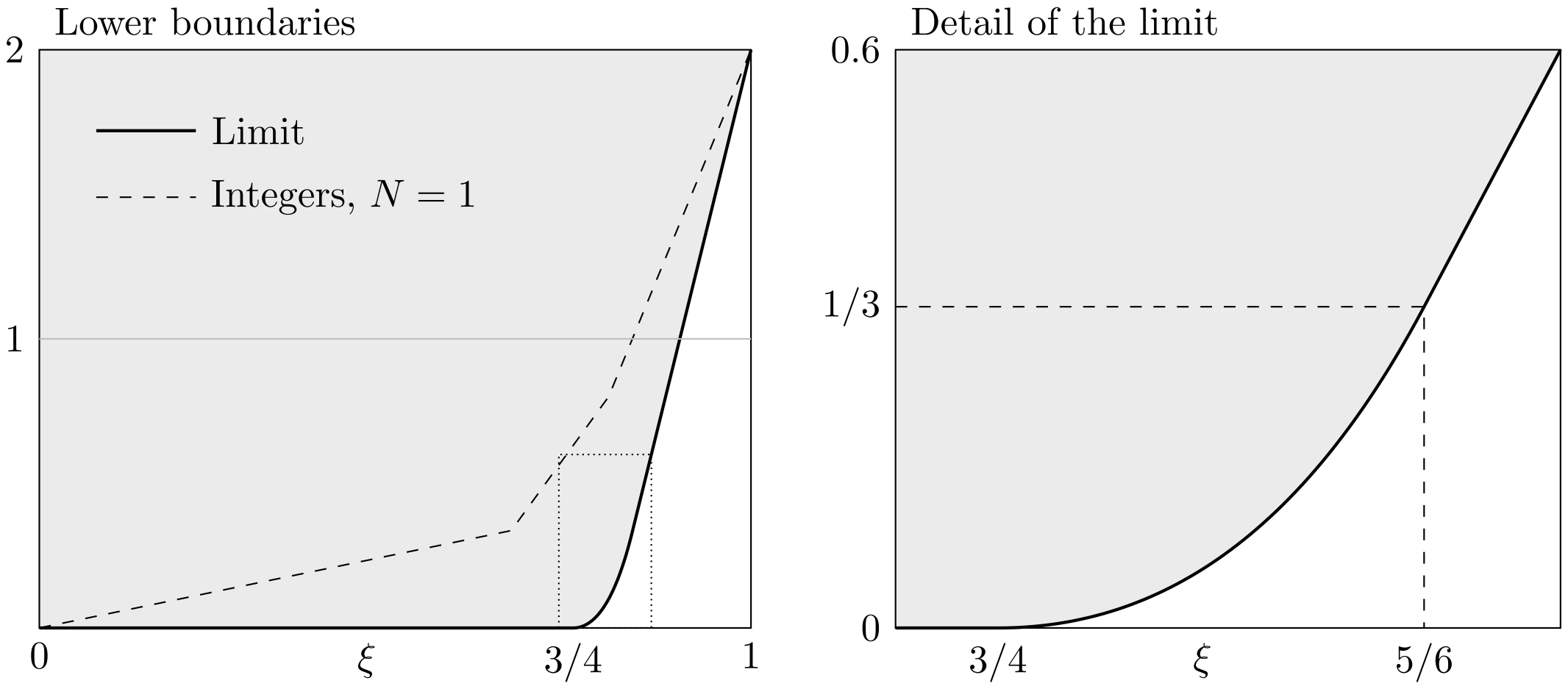
\begin{figure}[htbp]
\centering
\begin{tikzpicture}[font=\small]
\begin{scope}[x=6.4cm,y=2.6cm]
\fill[black!8] (0,0)--(.75,0) -- plot[domain=.75:.8333333,samples=55](\x,{(4*\x-3)^2/(2*(1-\x))})--(1,2)--(0,2)--cycle;
\draw[thick] (0,0)--(.75,0) -- plot[domain=.75:.8333333,samples=55](\x,{(4*\x-3)^2/(2*(1-\x))})--(1,2);
\draw[dashed] (0,0)--({124*63/(220*63-32*65)},{124*32/(220*63-32*65)})--(.8,.8)--(1,2);
\draw (0,0) rectangle (1,2);
\draw[densely dotted] (.73,0) rectangle (.86,.6);
\foreach \x/\l in {0/0,.75/{3/4},1/1} \node[below] at (\x,0){$\l$};
\node[left] at (0,2){$2$};
\draw[black!25,thin] (0,1)--(1,1);
\node[left] at (0,1){$1$};
\node[below] at (.46,0){$\xi$};
\node[above right] at (0,2){Lower boundaries};
\draw[thick] (.08,1.72)--(.22,1.72) node[right]{Limit};
\draw[dashed] (.08,1.49)--(.22,1.49) node[right]{Integers, $N=1$};
\end{scope}
\begin{scope}[shift={(7.7,0)},x=46cm,y=8.66667cm]
\fill[black!8] (0,0)--(.02,0) -- plot[domain=.02:.10333333,samples=65](\x,{(4*\x-.08)^2/(2*(.27-\x))})--(.13,.6)--(0,.6)--cycle;
\draw[thick] (0,0)--(.02,0) -- plot[domain=.02:.10333333,samples=65](\x,{(4*\x-.08)^2/(2*(.27-\x))})--(.13,.6);
\draw[dashed] (0,.333333)--(.103333,.333333)--(.103333,0);
\draw (0,0) rectangle (.13,.6);
\node[below] at (.02,0){$3/4$}; \node[below] at (.103333,0){$5/6$};
\node[below] at (.06,0){$\xi$};
\node[left] at (0,0){$0$};
\node[left] at (0,.333333){$1/3$};\node[left] at (0,.6){$0.6$};
\node[above right] at (0,.6){Detail of the limit};
\end{scope}
\end{tikzpicture}
\caption{Limit \eqref{eq:10.7} (solid) and level $1$ on the integer alphabet \eqref{eq:10.8} (dashed). The enlargement ($0.73\le\xi\le0.86$, $0\le z\le0.6$) shows the horizontal tangent at $\xi=3/4$.}
\label{fig:quad}
\end{figure}

For $\mathcal A=\mathbb Z\cap[-3,3]$ and $N=1$ (Figure~\ref{fig:quad}), set $y=\beta_1(A)$. By \eqref{eq:3.4} and \eqref{eq:3.6}, $A(-1)-A(0)\le2(y+1)/7$, $A(0)-A(1)\le2(y+1)/9$ and $A(-1)-A(1)\le(y+4)/4$. Reverse edges have zero height, so $A(v)-A(u)\le y(v-u)/(f(v)-f(u))$ for these pairs $u<v$. Maximizing $\xi\min\{32(y+1)/63,(y+4)/4,2\}-(1-\xi)y$ over $y\ge0$ shows
\begin{equation}\label{eq:10.8}
 \Gamma_1^C(\xi)=\Gamma_1^K(\xi)=\max\{32\xi/63,(220\xi-124)/65,6\xi-4\}.
\end{equation}
For both classes take successive drops $(2/7,2/9),(54/65,42/65),(1,1)$ at $y=0,124/65,4$, extending constantly on either side so that admissible exterior pairs share a plateau. For $T\ge32/63$ on this alphabet, taking $m=1$ in \eqref{eq:10.4} and applying \eqref{eq:10.8} shows
\[
 \frac{32}{63}=R_1^K(NT)\le R_N^K(T)\le R_1^K(T)=\frac{32}{63}.
\] In \eqref{eq:10.7} the minimum time is $1/3$.

\section{Uniform time and the size of the input ball}

For one-sided linear control see Coron and Nguyen \cite{cn}. With controls acting at both endpoints, we compare vanishing and optimized input radii.

For $r=\delta/\rho\in(0,1)$, define the staircase
\begin{equation}\label{eq:11.1}
 \chi(z)=\min(1+2z,(1+z)/2),\qquad z_0=-r,\quad z_{j+1}=\chi(z_j),\qquad m(r)=\min\{j:z_j\ge r\}.
\end{equation}
For any scalar projection of norm one, write $v$ for its value on $(U-p)/\rho$. Then $\sup v-\inf v\le\TV v\le1-\max(\sup v,-\inf v)$ rearranges to $\sup v\le\chi(\inf v)$. Since $\chi^{-1}(z)=-\chi(-z)$, pulling back the halfway thresholds $0,-1/3$ for even and odd counts yields
\[
 m(r)=\min\{k\ge1:1-r\ge d_k\},\qquad d_{2j}=2^{-j}\ (j\ge1),\qquad d_{2j+1}=\tfrac23\,2^{-j}\ (j\ge0).
\]

\smallskip\noindent \textbf{Proposition 10.1.} \textit{Fix $0<r<1$ and take $m(r)$ from \eqref{eq:11.1}. For each $\lambda_i(p)\ne0$,}
\begin{equation}\label{eq:11.2}T_C\ge T_K\ge(m(r)-C_{F,r}\rho)\frac{L}{|\lambda_i(p)|},\qquad T_0\ge(1-C_{F,r}\rho)\frac{L}{|\lambda_i(p)|}.
\end{equation}
\textit{If a speed vanishes at $p$, all three times satisfy $T_\#\gtrsim_F rL/\rho$. At full radius both prescribed times are infinite.}

\smallskip\noindent \emph{Proof.}
Project $(U-p)/\rho$ onto a unit eigenrow to obtain $v$. On $J_h=\{x\in(0,L):0<x+\lambda_i(p)h<L\}$, Taylor expansion and \eqref{eq:5.5} bound $\int_{J_h}|v(t+h,x+\lambda_i(p)h)-v(t,x)|\,\mathrm dx\le C_F h\rho$. For $|J_h|>0$, $\inf v(t+h)\le\sup v(t)+e(h)\le\chi(\inf v(t))+e(h)$. From $-r$ to $r$ in $m=m(r)$ steps of length $h=T/m$, the first supremum is $-r$. Thus $\operatorname{Lip}\chi=2$ implies $\inf v(jh)\le z_{j-1}+(2^j-1)e(h)$. For prescribed and free transfers respectively,
\begin{equation}\label{eq:overlap}
 e(h)=\frac{C_F h\rho}{L-|\lambda_i(p)|h},\qquad
 0<r-z_{m-1}\le(2^m-1)e(T/m),\qquad r/4\le e(T).
\end{equation}
Each bound requires positive overlap at its step length ($|\lambda_i(p)|T/m<L$ for the first, $|\lambda_i(p)|T<L$ for the second). Otherwise the corresponding time bound holds already. Under a single-step overlap, bisecting $J_T$ by a step from zero of height $r/2$ gives mean distance $\inf_{a\in\mathbb R}(|a|+|a-r/2|)/2=r/4\le e(T)$ for free targets, whereas opposite constant extremes $\pm r$ satisfy $2r\le e(T)$. This proves \eqref{eq:11.2} since $z_{m-1}<r$, and $T\gtrsim_F rL/\rho$ at zero speed. For $\lambda_i(p)\ne0$, $T_\#\ge L/|\lambda_i(p)|-o(1)$ if $\rho^2=o(\delta)$. For linear transport the error vanishes. Full radius follows from Proposition~4.5. \hfill$\square$

\subsection{Exact times for scalar constants}
For vanishing viscosity see L\'eautaud \cite{leautaud}. Take $p=0$, $f',f''>0$ locally, and set $H(z)=L/f'(\rho z)$.

\smallskip\noindent \textbf{Proposition 10.2.} \textit{For $0<r<1$ and $m=m(r)$ as in \eqref{eq:11.1}, the uniform times satisfy}
\begin{equation}\label{eq:prop102}
T_K(\rho,r\rho)=\sum_{j=0}^{m-1} H(z_j),\qquad 0\le T_C-T_K\le H(-r)-H(z_{m-1}).
\end{equation}
\textit{In particular} $T_C=T_K=H(-r)$ \textit{for} $0<r\le1/3$\textit{. At fixed} $r$, $T_C=m(r)L/f'(0)+O_{f,r}(\rho L)$\textit{. For affine fluxes of positive slope both times equal} $m(r)L/f'$.

\smallskip\noindent\emph{Proof.} \textit{Lower bound.} Steer $\boldsymbol\delta$ to $-\boldsymbol\delta$. If $T<\sum_{j=0}^{m-1}H(z_j)$, take $T=t_0>\cdots>t_m=0$ with $t_{j-1}-t_j=T H(z_{j-1})/\sum_{k=0}^{m-1}H(z_k)<H(z_{j-1})$. Suppose $\sup U(t_{j-1})\le q=\rho z_{j-1}$. If $\inf U(t_j)>q$, take $q<\theta\le\inf U(t_j)$. By \eqref{eq:10.3}, which requires no restriction on $\delta$, and Proposition~4.3, $t_{j-1}-t_j\ge L(\theta-q)/(f(\theta)-f(q))\to H(z_{j-1})$ as $\theta\downarrow q$, impossible. Hence $\inf U(t_j)/\rho\le z_{j-1}$ and the slice bound implies $\sup U(t_j)/\rho\le z_j$. But $t_m=0$ implies $r\le z_{m-1}<r$.

\textit{Upper bound.} For $-r\le x\le y\le r$, define $u_0=x$ and $u_{j+1}=\min\{y,\chi(u_j)\}$ from \eqref{eq:11.1}, stopping once $u_j=y$, and reverse for descents. Each edge $u\le v\le\chi(u)$ satisfies $\max(|u|,|v|)+v-u\le1$. Feeding its destination upstream thus respects the budget by comparison and variation decay. At most $m$ edges suffice. For $j\ge0$, step $j$ of the increasing sequence starts at $u\ge z_j$, so speeds $\ge f^\prime(\rho z_j)$ bound each duration by $H(z_j)$.

For general data take one step of duration $H(-r)$. Write $x,y$ for normalized left trace and target, negating both for a descent. Set $w=\min\{y,\max\{x,z_1\}\}$. Extend upstream by the state corresponding to $w$ with the original sign restored, downstream by the trace. If $w>x$, the normalized budget is at most $2r-|x|+w-x\le2r+z_1\le1$. Otherwise trace extension suffices. Speeds $\ge f^\prime(-r\rho)$ clear the interval. Since $w=y$ or $w\ge z_1$, $y\le\chi^{\circ(m-1)}(w)$. By $\chi^{-1}(z)=-\chi(-z)$ the remaining constants in physical order need at most $m-1$ edges in either case, costing at most $\sum_{j=0}^{m-2}H(z_j)$. At fixed $r$, the estimate $\sup_{|z|\le r}|H(z)-L/f'(0)|\lesssim_{f,r}\rho L$ proves the asymptotic formula. For affine fluxes use exact translation and constant $H$. \hfill$\square$

With speeds $(1,-1)$, $L=1$ and unit budget, steering $(-y,x)$ to $(x,-y)$ for $x,y\ge0$, $x^2+y^2=r^2$, $1\le T<3/2$ and $T-1<t<1/2$ forces the three states
\[
 (x,x),\quad(-y,x),\quad(-y,-y)
 \qquad\Longrightarrow\qquad 1\ge (2+\sqrt2)x+2y .
\]
Maximizing over the circle gives $T_K\ge3/2$ if $r\sqrt{10+4\sqrt2}>1$.

\subsection{Two regimes for a vanishing input ratio}

\smallskip\noindent \textbf{Proposition 10.3.} \textit{On $(0,1)$ at zero, consider $F=(2u,v,w/2+uv)$. For some $\eta_0>0$, all small $\rho$ and $0<\delta\le\eta_0\rho^2$,}
\begin{equation}\label{eq:prop103}
T_0=1,\qquad \delta/\rho^2\lesssim T_K-1\le T_C-1\lesssim\delta/\rho^2.
\end{equation}
\textit{There exist $\Lambda,r_*>0$ such that all three minimum times equal two when $\Lambda\rho<r\le r_*$, in particular for small budgets when $\rho^2=o(\delta)$ and $\delta=o(\rho)$. For each fixed small $\rho$ and every $0<r_0\le1$,}
\[
 \inf_{0<r\le r_0}T_\#(\rho,r\rho)=1\qquad(\#\in\{C,0,K\}),
\]
\textit{attained only for free targets.}

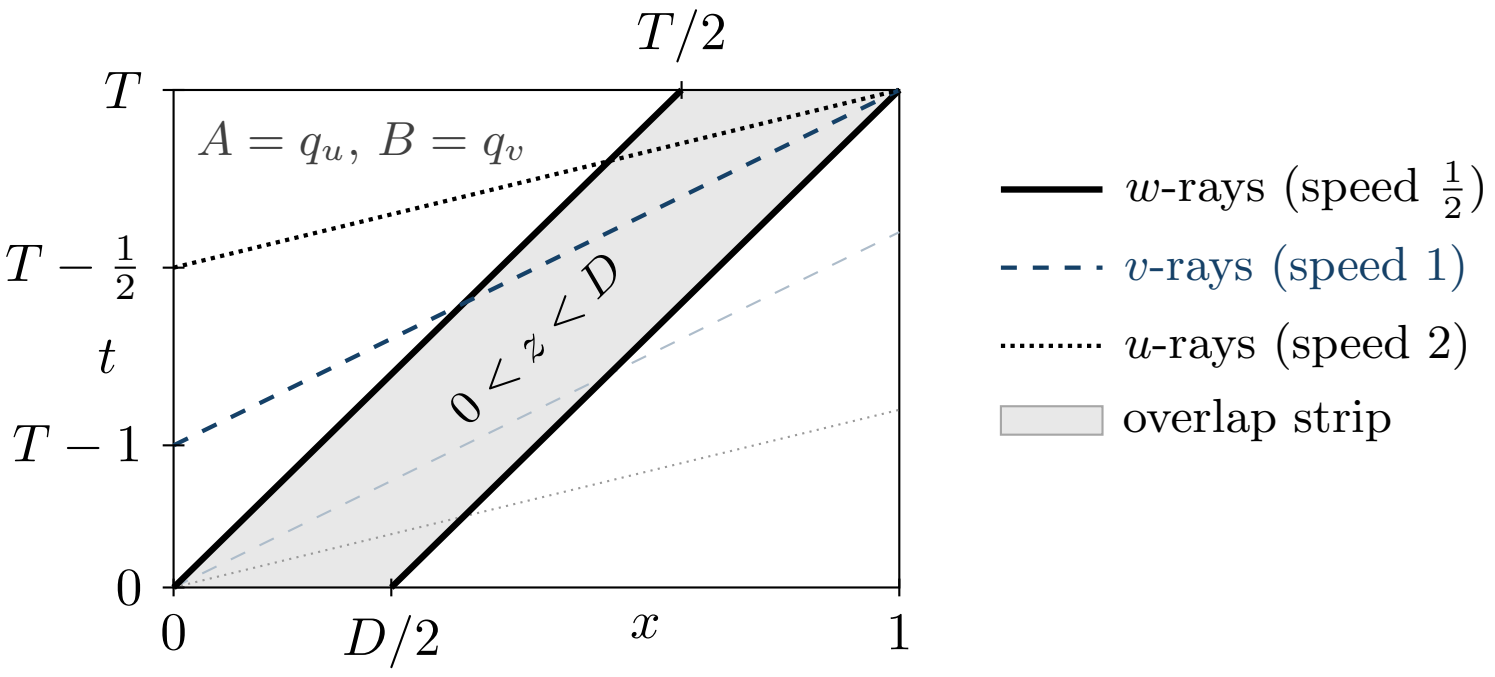
\begin{figure}[htbp]
\centering
\begin{tikzpicture}[font=\small,>=stealth,x=4.8cm,y=2.35cm]
\fill[black!9] (0,0) -- (0.3,0) -- (1,1.4) -- (0.7,1.4) -- cycle;
\draw (0,0) rectangle (1,1.4);
\draw[dashed,navy!35] (0,0) -- (1,1.0);
\draw[densely dotted,black!40] (0,0) -- (1,0.5);
\draw[very thick] (0,0) -- (0.7,1.4);
\draw[very thick] (0.3,0) -- (1,1.4);
\draw[dashed,navy,thick] (0,0.4) -- (1,1.4);
\draw[densely dotted,thick] (0,0.9) -- (1,1.4);
\foreach \x in {0, 0.3, 1} \draw (\x,-0.025) -- (\x,0.025);
\draw (0.7,1.375) -- (0.7,1.425);
\node[below] at (0,-0.02) {$0$};
\node[below] at (0.3,-0.02) {$D/2$};
\node[below] at (1,-0.02) {$1$};
\node[below] at (0.65,-0.02) {$x$};
\node[above] at (0.7,1.42) {$T/2$};
\foreach \y in {0, 0.4, 0.9, 1.4} \draw (-0.015,\y) -- (0.015,\y);
\node[left] at (-0.015,0) {$0$};
\node[left] at (-0.015,0.4) {$T-1$};
\node[left] at (-0.015,0.9) {$T-\tfrac12$};
\node[left] at (-0.015,1.4) {$T$};
\node[left] at (-0.05,0.65) {$t$};
\node[rotate=44.3,font=\footnotesize,fill=black!9,inner sep=1pt] at (0.50,0.70) {$0<z<D$};
\node[font=\footnotesize,black!75] at (0.26,1.25) {$A=q_u,\,B=q_v$};
\begin{scope}[shift={(1.14,1.12)}]
\draw[very thick] (0,0) -- (0.14,0) node[right,font=\footnotesize] {$w$-rays (speed $\tfrac12$)};
\draw[dashed,navy,thick] (0,-0.22) -- (0.14,-0.22) node[right,font=\footnotesize] {$v$-rays (speed $1$)};
\draw[densely dotted,thick] (0,-0.44) -- (0.14,-0.44) node[right,font=\footnotesize] {$u$-rays (speed $2$)};
\fill[black!9] (0,-0.69) rectangle (0.14,-0.61);
\draw[black!35] (0,-0.69) rectangle (0.14,-0.61);
\node[right,font=\footnotesize] at (0.14,-0.65) {overlap strip};
\end{scope}
\end{tikzpicture}
\caption{Characteristics in Proposition~10.3 for $1<T<2$, with $D=2-T$ and $S=3(T-1)$. Shaded: the $w$-overlap strip $0<z<D$. Above the upper dashed $v$-ray ($y=S$) the target $q$ fixes $B$, and above the upper dotted $u$-ray ($y+z=S+D$) it fixes $A$. Lighter rays mark $y=0$ and $y+z=0$.}
\label{fig:prop103}
\end{figure}

\smallskip\noindent\emph{Proof.} \textit{Step 1. Signal coordinates.} For $1\le T\le2$, set
\[
 z=2x-t,\qquad y=3(t-x),\qquad u=A(y+z),\quad v=B(y),\quad W=(3w-2uv)/4.
\]
The arguments $2t-x$ and $3(t-x)$ are constant along the respective characteristics. Taking right-continuous signals and using physical coordinates for the initial data and for a.e. time slice, we have
\[
 \partial_t+\tfrac12\partial_x=\tfrac32\partial_y\big|_z,\qquad
 \partial_x=2\partial_z-3\partial_y,
\]
so $w_t+\tfrac12w_x+(uv)_x=0$ reduces in distributions ($B^\prime$ a measure) to
\[
 \partial_y W=-u v_x/3=A(y+z)B'(y).
\]
Extend $A,B$ to $\mathbb R$ by boundary traces. For $-t<z<2-t$, the tail integral has $y$-derivative $-\partial_y W$, so
\begin{equation}\label{eq:11.3} W(t,(z+t)/2)+I_t(z)\ \text{depends only on }z,\qquad
 I_t(z)=\int_{[3(t-z)/2,\infty)} A(s+z)\,\mathrm dB(s).
\end{equation}
Cover the signal domains by a uniformly bounded number of overlapping slices. Truncation at $z=t-2s/3$ implies local $L^1$ continuity in time and, with norms taken on $\mathbb R$ for $A,B$ and on $(-t,2-t)$ for $I_t$,
\[
 N_0(A)+N_0(B)\lesssim\rho,\qquad N_0(I_t)\lesssim N_0(A)\TV_{\mathbb R} B .
\]
Initially $A(-x)=u(0,x)$ and $B(-3x)=v(0,x)$ a.e. Endpoint choices agree a.e. in $z$. Set $S=3(T-1)$, $D=2-T$. The target $q=(q_u,q_v,q_w)$ fixes $A$ above $S+D=2T-1$ and $B$ above $S$ (Figure~\ref{fig:prop103}). Thus $I_T=0$ on the terminal slice and \eqref{eq:11.3} reduces to
\begin{equation}\label{eq:matching}
 W(0,z/2)+I_0(z)=(3q_w-2q_uq_v)/4\qquad(\text{a.e. }0<z<D).
\end{equation}

\textit{Step 2. Lower bounds.} The second component $v_t+v_x=0$ cannot join opposite constants or flatten strictly monotone data before time $1$. Take $u(0)=v(0)=0$ and $D>0$. For opposite slow extremes $w(0)\equiv-\delta$ and $q=(0,0,\delta)$, \eqref{eq:matching} gives $I_0(z)=3\delta/2$ a.e. on $(0,D)$. For the initial step $w(0,x)=(\delta/2)\mathbf1_{\{x>D/4\}}$ against any free target, integrating \eqref{eq:matching} over $z\in(0,D)$ shows
\[
 \inf_{c\in\mathbb R}\|W(0,\cdot/2)-c\|_{L^1(0,D)}=\frac{3\delta D}{16}\le\|I_0\|_{L^1(0,D)}\lesssim\rho^2 D.
\]
In both cases $\delta D\lesssim\|I_0\|_{L^1(0,D)}\lesssim\rho^2 D$, forcing $T\ge2$ for large $\delta/\rho^2$. For opposite extremes $B$ returns to zero, so $\int\,\mathrm dB=0$. Subtract $A(z)$ from $A(s+z)$ on $[0,S]$. By translation, $\|I_0\|_{L^1(0,D)}\le S\TV A\TV B\lesssim S\rho^2$. Since either $S>3/2$ or $D\ge1/2$, this implies $S\gtrsim\delta/\rho^2$ for small $\delta/\rho^2$, proving the lower bound for $T_K$.

\textit{Step 3. Upper bounds.} Conversely, given $A,B$ satisfying \eqref{eq:matching} when $D>0$, setting
\[
 W(t,(z+t)/2)+I_t(z)=\begin{cases} W(0,z/2)+I_0(z), & z>0,\\ (3q_w-2q_uq_v)/4, & z<0, \end{cases}\qquad (-t<z<2-t)
\]
recovers $w$ with contact jumps via \eqref{eq:11.3}, and data, target, and signals bound the budget including jumps at the endpoints. At $T=2$ we have $D=0$, so no overlap condition is needed and extending the incoming signals by the target components, or by $0$ in the free case, completes the transfer. For small $\eta>0$, $a=\eta\rho$ and $\delta\le a^2/4$, take $T=1+S/3$ with
\[
 B=q_v-a\mathbf1_{[0,S)}\quad(y\ge0),\qquad
 S=\delta/a^2\ \text{if prescribed},\quad S=0,\ q=(0,B(0-)+a,0)\ \text{if free}.
\]
Set $A=q_u$ on $(0,\infty)\setminus[S,S+D)$. Isolating the atom of mass $a$ at $S$ in \eqref{eq:matching} yields, for a.e. $0<z<D$,
\begin{equation}\label{eq:11.4}
 aA(S+z)=(3q_w-2q_uq_v)/4-W(0,z/2)-\int_{[-3z/2,S)} A(z+s)\,\mathrm dB(s).
\end{equation}
On $\mathrm{BV}([0,D))$ take $G(z)=A(S+z)$ right-continuous, extend by zero to the left and use $\|G\|_e=\int_{[0,D)}e^{-z}\,\mathrm d|DG|$. At $G=0$, the right-hand side of \eqref{eq:11.4} has $\|\cdot\|_e$ norm $O(\delta)$. Each delay $S-s>0$ shifts the derivative right, discounting its norm by $e^{-(S-s)}$. Divide \eqref{eq:11.4} by $a$. The image of $G$ has norm $\le C\delta/a+\vartheta\|G\|_e$. The forcing term cancels when taking differences. For $Ca\le1/4$ the contraction factor satisfies
\[
 \vartheta\le\begin{cases}
  C\delta/a\le Ca/4 & \text{if }S=0\ \text{(free)},\\
  e^{-S}(1+CaS)\le1-S/2 & \text{if }S=\delta/a^2\ \text{(prescribed, }B\text{ constant on }[0,S)\text{)}.
 \end{cases}
\]
At the unique fixed point $\|G\|_e\lesssim\delta/a$ if free and $\|G\|_e\lesssim\delta/(aS)=a$ if prescribed. The endpoint jumps satisfy $|G(0+)-A(S-)|+|G(D-)-q_u|\le (1+e^D)\|G\|_e+O(\delta)$ since $|G(0+)|\le\|G\|_e$ and $\|G\|_\infty\le e^D\|G\|_e$. Take $\eta$ small and $\eta_0=\eta^2/4$. \hfill$\square$

\section{How much of the flux germ is needed?}

\subsection{Rational polygons and the countable upper bound}
Normalize on a common ball by
\begin{equation}\label{eq:12.1}
 (x',t')=(x,t)/L,\qquad u=(U-p)/b,\qquad f(u)=(F(p+bu)-F(p))/b .
\end{equation}
Divide both radii by $b$ and multiply the resulting times by $L$. For small budgets one may take $b=\sqrt\rho$ without knowing $\kappa(p)$. Sample $f$ to accuracy $h$ on
\[
 d\mathbb Z^n\cap\overline B_{3/2},\qquad m=N+1,\quad d=1/\lceil m^{5/2}\rceil,\quad h=m^{-5}.
\]
Let $\tilde f$ interpolate the samples multilinearly on $\overline B_1$ using cells selected by coordinatewise floor, even for derivatives on faces. Coverage holds for $\sqrt n\,d\le1/2$. The columns of $D\tilde f$ average parallel edge slopes. By affine exactness, segment integration and $D^2 f=O(b)$,
\begin{equation}\label{eq:12.2} \|\tilde f-f\|_\infty\le h+Cbd^2\le2h,\qquad
 \operatorname{Lip}(\tilde f-f)\le\sup\|D\tilde f-Df\|\lesssim bd+h/d\lesssim d.
\end{equation}

Use state mesh $h/m$, including \eqref{eq:3.5} and \eqref{eq:3.7}, rounding both normalized radii down to this mesh even in budgets. Test edges only for the analogues of $\mathscr U_N,\mathscr W_N$, taking $s=0$ for repeated letters:
\[
 \tilde f(v)-\tilde f(u)=s(v-u)+\zeta,\qquad \zeta\perp(v-u),\qquad |\zeta|\le6h.
\]
Retain \eqref{eq:3.4} for the drift and \eqref{eq:3.5} for the budget penalty. For $\widetilde P,\widetilde\beta_N$, sum \eqref{eq:4.2} penalties with the ordered eigenvalues $\tilde\lambda_i$ of $D\tilde f$, then apply \eqref{eq:3.6}. Form the convex hull of feasible planar $h$-nodes in \eqref{eq:3.8} algebraically. Use $[0,1]\times[0,2]$ if samples are missing or $D\tilde f$ lacks $n$ distinct real eigenvalues at any state grid point in $\overline B_1$.

\smallskip\noindent \textbf{Proposition 11.1.} \textit{In the variables of \eqref{eq:12.1}, let $\widetilde\Gamma_N$ be the lower boundary of the resulting convex hull and $\Gamma_N$ the exact lower boundary for a local or fixed-radius test. For small $b$ and large $N$,}
\begin{equation}\label{eq:12.3}
 \|\widetilde\Gamma_N-\Gamma_N\|_\infty\lesssim m^{-2}.
\end{equation}

\smallskip\noindent \emph{Proof.}
By \eqref{eq:12.2}, eigenvalue errors are $O(d)$ and accepted edges have true residual $\le6h+4h=10h$. For a mesh word $\tilde w$ of speeds $s_j$, apply \eqref{eq:4.10} at physical mesh $bh$, $\theta=KNh$, and divide by $b$. The resulting chord word $w$ of speeds $c_j$ satisfies
\[ \max_j|\tilde w_j-w_j|+\sum_j\bigl(|\Delta\tilde w_j-\Delta w_j|+|\Delta\tilde w_j|\,|s_j-c_j|\bigr)\lesssim Nh. \]
Conversely shrink an exact word by $1-C_nh$ to reserve budget and round at mesh $h/m$. Mean Jacobians shift by $O(bh)$. At $c_j$ the residual is $\le4h+O(bh+h/m)\le6h$. By orthogonal projection it bounds both $|\zeta_j|$ and $|\Delta\tilde w_j|\,|s_j-c_j|$, even for repeats. Summing the $O(h/m)$ rounding errors gives the same estimate. 
For grid words without a chord constraint, apply the rounding construction preceding \eqref{eq:4.11} between the two meshes, replacing words of budget $O(Nh)$ by the zero word. Thus triples, faces and penalties in \eqref{eq:3.5} match within $O(Nh)$. For $(X,Q)$ contract and round normalized cell means and net points within the rounded budget at cost $O(Nh/m)=O(h)$ per point. By \eqref{eq:3.6} the gain changes by $O(h)$ even if rounded targets leave $(Q-p)/b$.

Extend $A$ to both sets by McShane. At speeds $c_j$, the $N$ terms with prefactor $N$ in \eqref{eq:3.4} incur a drift error of $O(N^3h)$. Changing mesh speeds costs at most $\sum_j|\Delta\tilde w_j|\,|s_j-c_j|$ by \eqref{eq:4.1}. Since total jump length is $\le1$, the same weighted estimate and Lipschitz continuity in \eqref{eq:4.2} give
\[
 |\widetilde P(\tilde w)-P(w)|\lesssim Nh+d,\qquad
 |\widetilde\beta_N(A)-\beta_N(A)|\lesssim N^3h+d\lesssim m^{-2},
\]
since $h=m^{-5}$ and $d\asymp m^{-5/2}$. By \eqref{eq:12.2} and \eqref{eq:4.1} projected speeds are bounded and lower boundaries uniformly Lipschitz. Convexity keeps the hull above the graph before rounding. Interpolating adjacent heights rounded up thus costs $O(h)$. This proves \eqref{eq:12.3}, also for supplied data relative to the same net. Theorem~2.2(c) follows since $d^{-n}=O_n(m^{5n/2})$. \hfill$\square$

\smallskip\noindent \emph{Proof of the upper bound in Theorem~2.6.}
For $\Pi^0_3$ we use countable intersections of $F_\sigma$ sets and continuous reductions on zero-dimensional Polish spaces \cite[Secs.~22--23]{ke}. On $p+2^{-j}\overline B_{3/2}\subset\Omega$, require a $C^{1,1}$ bound $l$ after normalizing by \eqref{eq:12.1} and speed gaps $\ge1/l$. By \eqref{eq:5.7} and Section~4.3, each property amounts to testing its fixed-radius class of Section~3 at unit budget and data radius $1/l$ on paths without the chord constraint:
\begin{equation}\label{eq:12.4}
 \forall j_0\in\mathbb Z_{\ge1}\ \exists j,l\in\mathbb Z_{\ge1},\ j\ge j_0\colon\qquad
 \sup_{X,Q}\inf_{X\to Q,\ t\le l} e=0.
\end{equation}
By \eqref{eq:4.2}--\eqref{eq:4.3} and variation at most one, $C^1$ convergence implies uniform cost convergence on common paths. Thus the inner condition is relatively closed and \eqref{eq:12.4} is $\Pi^0_3$. Equip the rational tables in \eqref{eq:12.1} at $b=2^{-j}$ with the product topology inherited from the usual topology on $\mathbb Q$. For fixed $j,l$, project out the normalized flux subject to these gaps and sample errors $\le h$ at all levels. By Arzel\`a--Ascoli, compactness in $C^1$ preserves closedness. Dense grids with $h\to0$ fix $f$ on $\overline B_{3/2}$. \hfill$\square$

\subsection{Smooth curvature and finite queries}

\smallskip\noindent\textit{Step 1. Localized flat curvature perturbation.}
By transposition \cite[Lemma~4.2, p.~18]{banks}, binary matrices with finite row supports form a $\Pi^0_3$-complete set $\mathcal M$. Enumerate all nonempty finite lists of finitely supported binary rows once, each of height at most its index $k\ge1$. Fix positive weights totaling $1$ on all entries of list $k$. For a binary matrix $\chi$, let $c_k(\chi)$ be the weight of mismatches in the corresponding top rows. Thus $c_k=0$ exactly for a match.

Fix smooth $\psi>0$ on $(0,1)$ vanishing outside $(0,1)$. On each cell $0<t=2^kx-1<1$, set
\begin{equation}\label{eq:12.5}
 H'''(x)=e^{-2^k}\sum_{r=0}^3\left[3+(1-c_k)(-1)^r\binom3r\right]\psi(4t-r).
\end{equation}
Set $H'''(x)=e^{-1/x^2}$ for $x<0$ and $H'''(x)=0$ at the remaining nonnegative points. Integrate three times from zero. Since $\sum_{r=0}^3(-1)^r\binom3r r^m=0$ for $m=0,1,2$, the third primitive from zero of the $(1-c_k)$-term vanishes outside cell $k$, localizing changes. The bounds $C_m 2^{km}e^{-2^k}$ give flatness at $0$ and $C^\infty$-continuity in $\chi$. Among the four coefficients in \eqref{eq:12.5}, only $3c_k$ can vanish. Thus
\[ \chi\in\mathcal M\quad\Longleftrightarrow\quad
 H''' \text{ vanishes on open intervals arbitrarily near zero}.
\]
\Needspace{4\baselineskip}
\smallskip\noindent\textit{Step 2. Reduction from $\mathcal M$ and nondegeneracy.}
Applying \eqref{eq:8.5} with $\ell=(1,\dots,1)$ to \eqref{eq:9.1} produces a compact $C^\infty$ family $G_\chi$ sharing all jets at $0$. At $0$, $D\lambda_i r_j=0$ for $i\ne j$ and $\ell r_j=1$, so \eqref{eq:8.6} gives cross derivatives
\[
 D_U\lambda'_i r_j(0)=\lambda_i(0)-\lambda_j(0)\ne0\qquad(i\ne j).
\]
By simplicity, any autonomous quotient selects speeds constant along omitted fields, which is impossible. With both origins placed at the initial center, \eqref{eq:8.5} gives
\[
 x_y=1-\ell V,\qquad x_t=\ell G,\qquad |x-y|\lesssim\rho(|y|+t).
\]

For $\chi\in\mathcal M$, extend the transformed unit-interval data by boundary traces to length three. Projected straight arcs provide control in bounded time by Theorem~2.1 and Proposition~2.5, and restriction recovers a transfer for $G_\chi$. For $\chi\notin\mathcal M$, transform $X_*$ from \eqref{eq:dense} with zero middle components and restrict to the transformed unit interval. Pullback and projection preserve shock density and \eqref{eq:8.1} with $B=0$ by increasing reparametrization. Proposition~7.3 along the pulled-back center of speed $O(\rho)$ excludes constant arrival. Thus
\begin{equation}\label{eq:12.7}\mathsf{C}(G_{\chi},0)\Longleftrightarrow\mathsf{C}_0(G_{\chi},0)\Longleftrightarrow\chi\in\mathcal{M}.
\end{equation}
Because \eqref{eq:8.5} preserves brackets and short shocks and $H^{\prime\prime\prime}>0$ on the negative axis, Section~8.1 excludes two-family shock-invariant surfaces in dimension three. Approximating entries within $h$ on fine clopen cylinders maps continuously into the rational tables of Section~11.1.

\smallskip\noindent\textit{Step 3. Exact adaptive queries.}
Allow full jets of flux, speeds, eigenframe ($X_i=e_i^\top$), the state maps in \eqref{eq:9.1} and \eqref{eq:8.5}, and their local inverses. Allow local chord, integral, and Lax steps with speeds and inverses, together with fan strengths, states, edge speeds, and finitely many values with traces and one-sided jets.

Run a finite deterministic procedure on $\chi=0\in\mathcal M$. By \eqref{eq:12.5}, filling a sufficiently late row with ones preserves every jet of $H$ at the finitely many queried points, including endpoints and intermediate states. Endpoint jets determine chords implicitly via averaged eigenpairs at zero strength, \eqref{eq:9.2} fixes integral arcs, parameters or speeds fix endpoints transversely, and fans invert branchwise. Thus every answer persists although the new matrix lies outside $\mathcal M$, contradicting \eqref{eq:12.7}. Analytic fluxes and queries returning entire wave curves are excluded. \hfill$\square$

\section{Proofs of Theorems 2.7 and 2.8}

Use $X_i=\ell_i(p)$ as in Section~2.3 and index waves in string order.

\smallskip\noindent\emph{Proof of Theorem~2.7.} \textit{Sufficiency.} Lax admissibility and speed separation order the fronts $x_0-s(T-t)$ meeting at the prescribed $(x_0,T)$. Restrict to $(0,L)$ and apply Corollary~4.2 for closure. For finite chains of strength $\le r$ project the Lipschitz directions in \eqref{eq:shockexp} onto $X_i$. Each family has one sign. Sum absolute values over $i$ and absorb for small $|A-p|+r$ to obtain
\begin{equation}\label{eq:13.1} X_i(D-A)=\sum_{j:i_j=i}a_j+O(|A-p|+r)\sum_j|a_j|,\qquad
 \sum_j|a_j|\lesssim |D-A|.
\end{equation}
Taking limits, with the empty string when $D=A$, establishes the linear bound $r=C|D-A|$.

\textit{Necessity: self-similar blowup.} Rescale the fronts of \eqref{eq:prop51} via \eqref{eq:5.2} about $(x_0,T)$, with unperturbed wave speed $s$. Along a surviving portion, $|\Delta s|\lesssim|\beta|$ at each impact of strength $\beta$ by Lipschitz continuity. Pairs meet at most once, so $\sum|\Delta s|\lesssim\eta$ by \eqref{eq:6.4}. Between impacts $\mathrm dx/\mathrm dt=s+O(\nu)$. Choose $0\le t_0<T$ with $M(T-t_0)<\min(x_0,L-x_0)$ and set
\[
 \theta=\log\frac{T-t_0}{T-t},\qquad z=\frac{x-x_0}{T-t},\qquad z_\theta=z+s+O(\nu),\qquad
 (e^{-|z+s|})_\theta\le-|z_\theta|e^{-|z+s|}+C\nu .
\]

Weighting by $|a|$, summing over fronts, and integrating on $[0,R]$ via \eqref{eq:6.4}, we obtain $\operatorname{Var}_{[0,R]}^{L^1(I)}U^\nu_{\mathrm{res}}\lesssim_I 1+\nu R$ for $U^\nu_{\mathrm{res}}(\theta,z)=U^\nu(t,x_0+(T-t)z)$ on compact intervals $I$. Letting $\nu\downarrow0$ on each fixed $[0,R]$, lower semicontinuity implies $\sup_{R>0}\operatorname{Var}_{[0,R]}^{L^1(I)}U_{\mathrm{res}}\lesssim_I 1$ for the limit $U_{\mathrm{res}}$. Hence $U_{\mathrm{res}}(\theta,\cdot)$ converges locally in $L^1$ as $\theta\to\infty$ to a profile $W(z)$ whose self-similar solution $W(-x/t)$ for $t<0$ attains the jump by \eqref{eq:5.2} with admissible jumps and
\[
 W\in\mathrm{BV}_{\mathrm{loc}}(\mathbb R),\qquad D_z(F\circ W)=-zD_zW,\qquad \TV_{\mathbb R} W\le\eta .
\]
The jump fixes $W(-\infty)=A$, $W(+\infty)=D$, and speed separation orders wave families by decreasing speed. On each LD band $\lambda_i(W)$ is constant and any contact lies at $z=-\lambda_i(W)$, so at most one occurs.

\smallskip\noindent\textit{Necessity: structure of GN bands.} On a GN $i$-band, $D^dW$ is parallel to $r_i(W)$. The self-similar law then gives $\phi D^dW=0$ with $\phi(z)=\lambda_i(W(z))+z$. Since $D^d\phi=g_i(W)X_iD^dW+\mathrm dz$, the BV chain rule for $h_\tau$ as $\tau\downarrow0$, dominating jumps as well, implies
\[
 h_\tau(s)=\tau\arctan(s/\tau),\qquad \mathbf1_{\{\phi=0\}}D^d\phi=0,\qquad
 g_i(W)X_iD^dW=-\mathbf1_{\{\phi=0\}}\,\mathrm dz\le0 .
\]
Shocks also decrease $X_iW$. Between shocks of size $>\varepsilon$, transverse flow coordinates have zero diffuse part and $O(|a|^3)$ jumps by \eqref{eq:cubic}, totaling $\sum_{|a|\le\varepsilon}|a|^3\lesssim\varepsilon^2\TV W$. Matching each net $X_i$-drop by backward $r_i$-flow incurs Gronwall error $\lesssim\varepsilon^2\TV W$. Approximate the flow by small shocks and let $\varepsilon\downarrow0$ to get $D\in\mathcal B_{C\eta}(A)$. \hfill$\square$

\smallskip\noindent\emph{Proof of Theorem~2.8.}
In a GN family $i$ all shocks have negative strength, so \eqref{eq:13.1} and closure give $X_i(D-A)\le C(|A-p|+r)|D-A|$ on $\mathcal B_r(A)$. For $D=\mathscr S_i(a,A)$, $a>0$, \eqref{eq:3.1} would imply $a\le C^\prime(|A-p|+r)a<a$ locally since $|D-A|\lesssim a$. At $A=p$ this single jump has budget $2|D-p|\le\delta$ for small $a$, excluding exact transfer. For $0<mT<L$, apply the one-step estimate after \eqref{eq:overlap} to opposite extremes on a slowest eigenrow. Thus
\[
 \frac{2\delta}{\rho}\le e(T)=\frac{C_F T\rho}{L-mT}
 \quad\Longrightarrow\quad L-mT\le\frac{C_F T\rho^2}{2\delta}
 \quad\Longrightarrow\quad T\ge\frac Lm-\frac{C_F L\rho^2}{2m^2\delta}.
\]

For LD fields (cf.~\cite[Thm.~1.3]{ly}), extend $U_0,U_T\in\mathcal X_\delta$ by $p$ and evolve reversibly. Each wave portion crosses each vertical at most once per evolution. By \eqref{eq:6.4}, $\TV_t U(\cdot,x)\lesssim\delta$ a.e., hence everywhere by local $L^1_t$ continuity from $F(U)_x=-U_t$ and inversion. Splice the midline traces of $V=F(U)$ at $t=T/2$ and solve $V_x+(F^{-1}(V))_t=0$ in both spatial directions $x\gtrless L/2$, similarly bounding horizontal variation. By \eqref{eq:5.2} on wide strips, the original solutions agree with these semigroups. For $\pm F^{-1}$ on states $V,\widehat V$ within $F(p)+O(\delta)$, the averaged Jacobian speeds satisfy $\max_i|s_i(V,\widehat V)|\le m^{-1}+C\delta$. Hence, for $T>L(m^{-1}+C\delta)$, applying \eqref{eq:cutoff} to $\pm F^{-1}$ with cone speed in $(m^{-1}+C\delta,T/L)$ recovers $U_0,U_T$ on $(0,L)$. \hfill$\square$

\smallskip\noindent \textbf{Remark 12.1.} In the plane, linearization makes $w_j$ strictly increasing in transverse strength at fixed total drop $a=X_i(A-D)>0$. If the curvature does not change sign, \eqref{eq:7.1} and Lemma~6.2 trap all GN $i$-shock strings between a single $i$-shock and the backward $r_i$-flow. By \eqref{eq:cubic}, subdividing the $i$-shock into $N$ equal parts approaches the backward-flow endpoint within $O(a^3/N^2)$, and continuously varying the splitting strengths at fixed total drop $a$ gives every intermediate value. The closure of the endpoint set therefore has the full closed interval of $w_j$ values between these two endpoints as its $w_j$-image.

For local control to constants when all speeds have one strict sign, it suffices to impose the target at inflow. For planar systems with opposite-sign speeds and one LD field, reflect space if needed so that the LD field is left-going, replace the straight rarefaction arc in Section~6.2 by its contact curves, and apply Proposition~4.5.

\Needspace{7\baselineskip}
\section*{Acknowledgments}
The authors used OpenAI's ChatGPT and Codex and Google's Gemini to assist with literature search, proof exploration, and manuscript editing. All mathematical arguments and the final text were independently verified by the authors, who take full responsibility for all content.

A Lean~4 formalization of the main results is available at\newline {\urlstyle{same}\url{https://github.com/liuzhaobo-site/geometry-lean}}.

\Needspace{8\baselineskip}
\end{document}